\documentclass[11pt,a4paper]{article}
\usepackage[T1]{fontenc}
\usepackage{lmodern} 
\usepackage[margin=28mm]{geometry}
\usepackage{amsmath,amssymb,amsthm,mathtools}
\usepackage{xcolor}
\usepackage[hidelinks]{hyperref}
\usepackage[nameinlink,noabbrev]{cleveref}
\crefname{theorem}{Theorem}{Theorems}
\crefname{corollary}{Corollary}{Corollaries}
\crefname{definition}{Definition}{Definitions}
\crefname{proposition}{Proposition}{Propositions}
\crefname{remark}{Remark}{Remarks}
\crefname{section}{Section}{Sections}
\numberwithin{equation}{section}
\newtheorem{theorem}{Theorem}[section]
\newtheorem{proposition}[theorem]{Proposition}
\newtheorem{lemma}[theorem]{Lemma}
\newtheorem{corollary}[theorem]{Corollary}
\theoremstyle{definition}
\newtheorem{definition}[theorem]{Definition}
\theoremstyle{remark}
\newtheorem{remark}[theorem]{Remark}
\newcommand{\R}{\mathbb R}
\newcommand{\Rp}{\mathbb R_+}
\newcommand{\dd}{\,\mathrm d}
\newcommand{\ii}{\mathrm i}
\newcommand{\one}{\mathbf 1}
\newcommand{\Hnu}{\mathcal H_\nu}
\newcommand{\norm}[1]{\lVert #1\rVert}
\newcommand{\ip}[2]{\langle #1,#2\rangle}
\DeclareMathOperator{\supp}{supp}
\allowdisplaybreaks[1]
\title{Uniform Hankel spectral inequalities and observability
of Schr\"odinger equations with inverse-square potentials without geometric control}
\author{Longben Wei, Hui Xu}
\date{}
\begin{document}
	\maketitle
\begin{abstract}
In this paper, we prove a Logvinenko--Sereda uncertainty
principle for the Hankel transform of order $\nu\ge-1/2$
with a constant independent of $\nu$. If the Hankel
transform is supported in $|k^2-\lambda|\le\delta$,
the constant can be chosen independently of both $\nu$
and $\lambda$. By expanding in spherical harmonics we
deduce a uniform spectral inequality on radial thick sets
for functions whose Fourier transforms are supported in
a shell of radius $R$ and half-width $R^{-1}$.  As an application, we characterize the measurable radial sets from which the Schr\"odinger equation with potential $\beta|x|^{-2}$ on $\R^n$ is observable in some finite time. They are precisely the thick sets. In particular, we obtain
a new class of observable sets without geometric control,
which may even have empty interior. Moreover, for fixed
thickness parameters of the radial profile, the observation
time and the cost of exact control can be chosen uniformly
for $n\ge2$ and $\beta\ge-(n-2)^2/4$.
\end{abstract}
	\noindent\textbf{Keywords:} Hankel transform; spectral inequalities;
	thick sets; inverse-square potentials; observability and exact
	controllability.
	
	\smallskip
	\noindent\textbf{2020 Mathematics Subject Classification:}
	42B10, 35Q41, 93B07, 93B05.
	
\section{Introduction}\label{intro:section}

\subsection{Two uncertainty principles for the Hankel transform}

How does the constant in the Logvinenko--Sereda theorem
for the Hankel transform depend on its order?
This question arose from the authors' previous joint
work~\cite{WDX}, where we studied the observability of
Schr\"odinger equations with inverse-square potentials on
the half-line and established a Logvinenko--Sereda type
theorem for the Hankel transform with a constant depending
on its order.

The same question arises even for the ordinary Fourier
transform on $\R^2$. Indeed, writing a function in polar
coordinates and expanding it in a Fourier series with
respect to the angular variable, one encounters a Hankel
transform of order $|m|$ for each $m\in\mathbb Z$.
Thus, to obtain a spectral inequality on a union of
concentric annuli by this approach, one needs an estimate
which is uniform in $m$.

Let $\Rp=(0,\infty)$. We use Lebesgue measure on $\Rp$ and normalize
the Hankel transform of order $\nu\ge-1/2$ by
\begin{equation}\label{intro:hankel}
	(\Hnu f)(k)
	=\int_0^\infty \sqrt{rk}\,J_\nu(rk)f(r)\dd r .
\end{equation}
Initially defined for $f\in C_c^\infty(\Rp)$,
this transform extends uniquely to a unitary involution
on $L^2(\Rp)$. Here $J_\nu$ denotes the Bessel function of the first
kind. We write $\one_E$ for multiplication by the characteristic
function of $E$.

\begin{definition}\label{def:thick}
	For $0<\gamma\le1$ and $L>0$, a measurable $E\subset\Rp$ is
	$(L,\gamma)$-thick if
	\begin{equation}\label{eq:thick}
		|E\cap[s,s+L]|\ge\gamma L\qquad(s\ge0).
	\end{equation}
	We say $E$ is thick if such $L,\gamma$ exist.
\end{definition}

Our first result is a quantitative Logvinenko--Sereda theorem
for the Hankel transform, uniform in the order $\nu$.

\begin{theorem}\label{thm:low}
	For every $0<\gamma\le1$, there exists $c_\gamma>0$, depending
	only on $\gamma$, such that for every $L>0$, $B>0$,
	$\nu\ge-1/2$, every $(L,\gamma)$-thick set $E$, and every
	$f\in L^2(\Rp)$ with $\supp\Hnu f\subset[0,B]$, we have
	\[
	\norm f_2\le \exp\!\big(c_\gamma(1+LB)\big)\norm{\one_Ef}_2 .
	\]
\end{theorem}
We point out that, for $\nu=-1/2$ and $1/2$ the transform in \eqref{intro:hankel} reduces to the cosine and sine transform, respectively. In this two cases, reflection about the origin reduces the following estimate to the classical Logvinenko--Sereda inequality, in the quantitative form of Kovrijkine~\cite{Kovrijkine}.

Ghobber and Jaming~\cite{GJ} established a
Logvinenko--Sereda theorem for the Fourier--Bessel transform
for each fixed $\nu\ge0$, where the relative density of $E$
is measured with respect to $r^{2\nu+1}\dd r$.
Using the equivalent characterization of relative density
given by Jaye and Sethi~\cite[Proposition~2.1]{JS}, their
result yields a version of \cref{thm:low} with a constant
depending on $\nu$. In \cref{thm:low}, both the hypothesis
on $E$ and the constant in the conclusion are independent
of $\nu$. Thus, \cref{thm:low} improves upon the result of Ghobber
and Jaming~\cite{GJ} by removing the dependence of the
constant on $\nu$ and extending the range of $\nu$ to
$[-1/2,\infty)$.

Suppose now that the interval supporting $\Hnu f$ is far from the
origin. For fixed order, estimates on translated intervals of a given
length were studied in \cite{JS,WDX}. For the Schr\"odinger equation
the relevant intervals are obtained by translating in the variable
$k^2$.
For $\lambda\ge0$ and $\delta>0$ set
\begin{equation}\label{eq:window}
	I_{\lambda,\delta}
	=\{k\ge0:|k^2-\lambda|\le\delta\}
	=\big[\sqrt{(\lambda-\delta)_+},\,\sqrt{\lambda+\delta}\big].
\end{equation}
Here $(s)_+=\max\{s,0\}$ and $\delta$ is the half-width of
the energy window. For $\lambda=R^2>\delta$, the corresponding
wave-number interval has length
\begin{equation}\label{eq:width}
	|I_{R^2,\delta}|=\frac{2\delta}{\sqrt{R^2+\delta}+\sqrt{R^2-\delta}}
	\sim\frac{\delta}{R}\qquad(R\to\infty).
\end{equation}

For $\lambda=R^2$, a direct application of \cref{thm:low} with
$B=\sqrt{R^2+\delta}$ costs an exponential in $LR$. It gives the
same bound if we fill in the whole gap between zero and the left
endpoint of $I_{R^2,\delta}$. Taking account of \eqref{eq:width}
allows us to remove the dependence on $R$ altogether.

\begin{theorem}\label{thm:bands}
	For every $L>0$, $0<\gamma\le1$, and $\delta>0$, there exists
	$K=K(\gamma,L^2\delta)\ge1$ such that for every $(L,\gamma)$-thick
	set $E$, every $\nu\ge-1/2$, every $\lambda\ge0$, and every
	$f\in L^2(\Rp)$,
	\begin{equation}\label{intro:energy-estimate}
		\supp\Hnu f\subset I_{\lambda,\delta}
		\quad\Longrightarrow\quad
		\norm f_2^2\le K(\gamma,L^2\delta)\norm{\one_E f}_2^2 .
	\end{equation}
For an absolute constant $C>0$, one may take
	\[
	K(\gamma,L^2\delta)
	=\exp\!\bigl(C(1+L^2\delta)\gamma^{-7/2}\log(2/\gamma)\bigr).
	\]
\end{theorem}

\Cref{thm:bands} is closely related to a question raised by
G.~Wang in his ICM 2026 contribution~\cite{WangICM}.
To explain this connection, recall that a measurable set
$\Omega\subset\R^n$ is thick if there exist $a>0$ and $\eta>0$
such that
\[
 |\Omega\cap(x+[0,a]^n)|\ge\eta a^n\qquad(x\in\R^n).
\]
In \cite[Section~3, (Q2)(v), p.~260]{WangICM}, Wang asked whether every thick set
$\Omega\subset\R^n$ admits a constant $C_\Omega>0$ such that
\[
 \norm u_{L^2(\R^n)}\le C_\Omega\norm u_{L^2(\Omega)}
 \quad\text{whenever}\quad
 \supp\widehat u\subset
 \{\xi\in\R^n:\bigl||\xi|-R\bigr|<R^{-1}\},
\]
for all sufficiently large $R$ and all $u\in L^2(\R^n)$.
Here and below the Fourier kernel is $e^{-\ii x\cdot\xi}$.

We give a partial answer to this question. Let
\[
 \Omega_E=\{x\in\R^n:|x|\in E\},\qquad E\subset\Rp\ \text{measurable}.
\]
Then $\Omega_E$ is thick if and only if $E$ is thick in the sense
of \cref{def:thick} (see \cref{sec:geometry}). For such sets Wang's
inequality holds for every $R\ge1$ and every $u$ as above. Indeed,
\[
 \bigl||\xi|-R\bigr|<R^{-1}
 \quad\Longrightarrow\quad
 \bigl||\xi|^2-R^2\bigr|<2+R^{-2}\le3.
\]
On spherical harmonics of degree $\ell$, the Fourier transform in
the radial variable is, after conjugation and up to a constant of
modulus one, the Hankel transform of order $\ell+(n-2)/2$.
Since restriction to $\Omega_E$ preserves orthogonality in the
angular variables, we may sum \eqref{intro:energy-estimate} with
$\lambda=R^2$ and $\delta=3$ over all degrees. This gives
$C_{\Omega_E}=K(\gamma,3L^2)^{1/2}$. In particular, only the
observation set is assumed to be radial.

\subsection{Observable sets for the Schr\"odinger equation}

Let $H=-\Delta+V$ be a self-adjoint Schr\"odinger operator on
$L^2(\R^n)$ with real potential $V$. Consider
\[
 \ii\partial_tu=Hu,\qquad u(0,x)=u_0(x),\quad x\in\R^n.
\]
We call a measurable set $\Omega\subset\R^n$ an \emph{observable set}
for $H$ in time $T>0$ if there exists a constant $C>0$ such that
\[
 \norm{u_0}_{L^2(\R^n)}^2
 \le C\int_0^T\!\int_\Omega |e^{-\ii tH}u_0(x)|^2\dd x\dd t
 \qquad\text{for all }u_0\in L^2(\R^n).
\]
We call $\Omega$ an observable set for $H$ if this observability
inequality holds for some $T>0$.

For the wave equation, high frequency solutions can remain
concentrated near a ray throughout the observation time. This is
the familiar obstruction underlying the geometric control condition
(GCC). In Euclidean space the rays are straight lines. Owing to
dispersion, the geometry of observable sets for the Schr\"odinger
equation is quite different. Even a set whose complement contains
an infinite straight tube can be observable for $-\Delta$.

What geometric condition should replace GCC? For the free
Schr\"odinger equation on $\R^n$, thickness is necessary
\cite{WWZ,HWW}. In dimension one it is also sufficient
\cite{HWW}. It is conjectured that every measurable thick set
in $\R^n$, $n\ge2$, is observable for $-\Delta$, see \cite[Section~3, (Q2)(v), p.~260]{WangICM}.

By Miller's spectral criterion for observability~\cite{Miller},
the above conjecture admits an equivalent formulation in terms
of spectral window estimates (see also Huang, Wang and
Wang~\cite{HWW} and Wang~\cite{WangICM}). More precisely,
$\Omega$ is an observable set for $-\Delta$ if and only if
there exist $\delta,C>0$ such that
\[
 \norm u_{L^2(\R^n)}\le C\norm u_{L^2(\Omega)}
\]
for all $\lambda\ge0$ and all $u\in L^2(\R^n)$ satisfying
\[
 \supp\widehat u\subset
 \{\xi\in\R^n:\bigl||\xi|^2-\lambda\bigr|\le\delta\}.
\]
The low-energy case follows directly from the
Logvinenko--Sereda theorem. The high-energy case, in view
of \eqref{eq:width} and the identity
\[
 \bigl||\xi|^2-R^2\bigr|
 =(|\xi|+R)\bigl||\xi|-R\bigr|,
\]
is equivalent to the spectral inequality in Wang's
question with $c_\Omega/R$ in place of $1/R$ for some
$c_\Omega>0$. For radial thick sets, \cref{thm:bands}
allows any prescribed $c_\Omega>0$, in particular
$c_\Omega=1$ as in Wang's question.

Several classes of observable sets are known in higher dimensions.
T\"aufer~\cite{Taufer} proved observability in every positive time
from any nonempty open set periodic with respect to a full-rank
lattice. A periodic array of small balls gives the straight tube
example mentioned above. In the plane, Le Balc'h and Martin~\cite{LM}
allowed measurable periodic sets of positive measure and bounded
periodic potentials with the same periods. More recently, Le Balc'h
and Yu~\cite{LY} obtained another class of observable sets which
may fail GCC. Their density conditions are imposed on balls
$B(x,\rho(x))$ with $\rho(x)\to0$ as $|x|\to\infty$. Their proof
uses uncertainty principles of Shubin, Vakilian and Wolff and of
Kovrijkine for sets with decaying densities.

The Hankel estimates above give a different family of examples.
Consider
\[
 \Omega_{\mathrm{alt}}=\bigcup_{j\ge0}
 \{x\in\R^n:2j<|x|<2j+1\}.
\]
Its radial profile is $(2,1/2)$-thick. A line tangent to the sphere
of radius $2j+3/2$ stays in the unobserved annulus for a distance
comparable to $\sqrt j$ on either side of the point of tangency.
Moreover, the ball of radius $1/4$ about this point misses
$\Omega_{\mathrm{alt}}$, so the shrinking-ball conditions in
\cite{LY} fail as well. We can even replace each interval $(2j,2j+1)$
by $2j+F$, where $F\subset(0,1)$ is a fixed compact nowhere dense
set of positive measure. The resulting set has empty interior and
is still observable, since its radial profile is $(2,|F|/2)$-thick.

\subsection{The inverse-square potential}
The applications of our results are not limited to the free Schr\"odinger equation. In fact, they also apply to the Schr\"odinger equation associated with the operator
\[
 P_\beta=-\Delta+\frac{\beta}{|x|^2},\qquad
 n\ge2,\qquad \beta\ge-\frac{(n-2)^2}{4},
\]
with the Friedrichs realization specified below.
Moreover, we shall show that the characterization of
radial observable sets for $P_\beta$ is exactly the same as in the free case. Indeed, writing
$u(r\theta)=r^{-(n-1)/2}f(r)Y_\ell(\theta)$ for a spherical harmonic
$Y_\ell$ of degree $\ell$, we obtain the radial expression
\[
 -f''(r)+\frac{\nu_\ell^2-1/4}{r^2}f(r),\qquad
 \nu_\ell=\sqrt{\left(\ell+\frac{n-2}{2}\right)^2+\beta}.
\]
At the Hardy threshold the lowest order is zero, whereas
$\nu_\ell\to\infty$ for every fixed $n$ and $\beta$.

We first state our results on the half-line. For $\nu\ge-1/2$,
we consider the following self-adjoint realization of the
differential expression $-\partial_r^2+(\nu^2-1/4)r^{-2}$,
\begin{equation}\label{intro:operator}
    L_\nu=\Hnu M_{k^2}\Hnu,\qquad
    D(L_\nu)=\{f\in L^2(\Rp): k^2\Hnu f\in L^2(\Rp)\},
\end{equation}
where $M_{k^2}$ denotes multiplication by $k^2$.
We note that, for $\nu\ge0$, this coincides with the Friedrichs
realization (see~\cite{EK}), whereas for $-1/2\le\nu<0$,
it differs from the Friedrichs extension.
In particular, $L_{-1/2}$ and $L_{1/2}$ are the Neumann
and Dirichlet Laplacians on the half-line, respectively.
Only nonnegative orders occur in the full-space problem.

For the observability estimates, we take $\delta=L^{-2}$
and write
\begin{equation}\label{intro:constants}
    K_\gamma=K(\gamma,1),\qquad
    T_*=\pi L^2\sqrt{2K_\gamma+1},\qquad
    C_T=\frac{4K_\gamma T}{T^2-T_*^2}
    \quad(T>T_*).
\end{equation}
By Miller's spectral criterion~\cite{Miller}, our uniform
spectral window estimate yields the following observability
inequality on the half-line, with both the time threshold
and the observability constant independent of $\nu$.
\begin{theorem}\label{thm:halfline}
	For every $(L,\gamma)$-thick set $E$, every $\nu\ge-1/2$, every
	$T>T_*$ and $f\in L^2(\Rp)$,
	\begin{equation}\label{intro:half-line-observation}
		\norm f_2^2\le C_T\int_0^T\norm{\one_E e^{-\ii tL_\nu}f}_2^2\dd t .
	\end{equation}
\end{theorem}

Since the same $T_*$ and $C_T$ work for every $\nu_\ell$,
the spherical harmonic decomposition yields the following
spectral and observability inequalities for the free
Schr\"odinger equation and the Schr\"odinger equation
with an inverse-square potential in higher dimensions.

\begin{theorem}\label{thm:full}
    Let $n\ge2$ and $\beta\ge-(n-2)^2/4$. Let $P_\beta$
    be the Friedrichs operator associated with the closure
    of the quadratic form
    \[
        q_\beta[u]=\int_{\R^n}
        \big(|\nabla u|^2+\beta|x|^{-2}|u|^2\big)\dd x,
        \qquad u\in C_c^\infty(\R^n\setminus\{0\}).
    \]
    Suppose that $E$ satisfies \eqref{eq:thick}.
    Then the following estimates hold.
    \begin{enumerate}
        \item For every $\lambda\ge0$, $\delta>0$ and
        $u\in L^2(\R^n)$ satisfying
        $u=\one_{[\lambda-\delta,\lambda+\delta]}(P_\beta)u$,
        we have
        \begin{equation}\label{intro:full-space-window}
            \norm{u}_{L^2(\R^n)}^2
            \le K(\gamma,L^2\delta)
            \norm{u}_{L^2(\Omega_E)}^2.
        \end{equation}

        \item For every $T>T_*$ and $u_0\in L^2(\R^n)$,
        we have
        \begin{equation}\label{intro:full-space-observation}
            \norm{u_0}_{L^2(\R^n)}^2
            \le C_T\int_0^T\!\int_{\Omega_E}
            |e^{-\ii tP_\beta}u_0(x)|^2\dd x\dd t.
        \end{equation}
    \end{enumerate}
    For fixed radial thickness parameters $L$ and $\gamma$,
    the constants are independent of $n$ and $\beta$
    throughout the stated range.
\end{theorem}

\begin{remark}
    When $\beta=0$, we have $P_0=-\Delta$, and the spectral
    localization condition in Theorem~\ref{thm:full}(1)
    is equivalent to
    \[
        \supp\widehat u\subset
        \{\xi\in\R^n:\big||\xi|^2-\lambda\big|\le\delta\},
    \]
    with the Fourier kernel $e^{-\ii x\cdot\xi}$.
    Thus, \eqref{intro:full-space-window} answers the spectral
    formulation of Wang's question in the affirmative for
    radially symmetric thick sets.
\end{remark}

Conversely, by considering only the constant spherical
harmonic, we shall show that the thickness condition in
\cref{thm:full} is optimal. In fact, even a spectral
inequality on a single spectral window at the bottom of
the spectrum implies the thickness of $E$.

\begin{corollary}\label{cor:characterization}
	Fix $n\ge2$ and one admissible $\beta$. For a measurable radial region
	$\Omega_E$ the following are equivalent:
	\begin{enumerate}
		\item $E$ is thick on the half-line;
		\item $\Omega_E$ is volume thick in $\R^n$ in the usual fixed-scale sense (equivalently, it satisfies $n$-GCC);
		\item \eqref{intro:full-space-window} holds at $\lambda=0$ for some
		$\delta>0$ with a finite constant;
		\item \eqref{intro:full-space-observation} holds for some finite $T>0$
		with a finite constant.
	\end{enumerate}
	For each fixed half-line realization \eqref{intro:operator}, thickness,
	observation on one window at zero, and time observation at some time
	are likewise equivalent.
\end{corollary}

By the Hilbert uniqueness method~\cite{Lions1988}, we also obtain
exact controllability. More precisely, given $T>T_*$ and
$u_0,u_1\in L^2(\R^n)$, one can choose $h\in L^2((0,T)\times\Omega_E)$
such that, extending $h$ by zero outside $\Omega_E$, the solution of
\[
 \ii\partial_tu=P_\beta u+h,\qquad u(0)=u_0
\]
satisfies $u(T)=u_1$ and
\[
 \norm h_{L^2((0,T)\times\Omega_E)}
 \le \sqrt{C_T}\,\norm{u_1-e^{-\ii TP_\beta}u_0}_{L^2(\R^n)}.
\]
We give the argument in \cref{cor:control}.

\subsection{Related results and outline of the proof}

To our knowledge, previous characterizations of measurable observable
sets for the inverse-square Schr\"odinger equation on unbounded
Euclidean domains concern the one-dimensional half-line problem.
See our earlier work~\cite{WDX,XWD} for results at fixed order.
In higher dimensions \cref{thm:full} gives a sufficient condition
for observability of arbitrary initial data, and
\cref{cor:characterization} shows that this condition is necessary
among measurable radial sets. For the one-dimensional equation
with a bounded continuous potential, see Su, Sun and Yuan~\cite{SSY}.
For other aspects of inverse-square potentials we refer to Burq
et al.~\cite{BPST} for Strichartz estimates, Miao, Zhang and
Zheng~\cite{MZZ} for the spherical harmonic decomposition, and
Vancostenoble and Zuazua~\cite{VZ} for boundary control on bounded
domains.

The width of the shell matters even in the free case. Green, Jaye
and Mitkovski~\cite{GJM} proved estimates for shells of fixed radial
width when observation takes place on a neighborhood of a set
satisfying a straight-line geometric control condition. For
$\Omega_{\mathrm{alt}}$ the estimate on shells of fixed radial width
fails (see \cref{rem:wide-fails}), although the estimate on every
fixed energy window holds.

In \cref{sec:low} we use a recurrence for Bessel functions to estimate
successive derivatives and approximate from the right endpoint of
each interval. This proves \cref{thm:low} and settles the bounded
energy part of \cref{thm:bands}. At energy $R^2$ the difficulty is
that the turning point of the radial equation moves with $\nu$.
The kernel estimates in \cref{sec:kernels} use the factor $R^{-1}$
in \eqref{eq:width} to bound the mass on short intervals. In
\cref{sec:core} we then estimate the mass in the forbidden region,
prove local observation in the oscillatory region and use an elliptic
extension on intervals where the coefficient remains bounded.
In \cref{sec:applications}, we derive the observability
inequalities for the Schr\"odinger equations on the half-line
and on $\R^n$ and establish the corresponding exact
controllability result. Finally, in \cref{sec:geometry},
we characterize the radial observable sets for $P_\beta$
and construct examples of observable sets which fail to
satisfy the $1$-GCC. We also show that the uniform spectral
inequality on these sets fails for Fourier shells of fixed
radial width.

\section{Preliminaries and proof of Theorem~\ref{thm:low}}
\label{sec:low}

In this section, we first recall two basic identities for
$L_\nu$ which will be used in \cref{sec:core,sec:applications}.
We then prove \cref{thm:low} and give an explicit estimate
of the constant in terms of $\gamma$ and $LB$, which will
be used in the proof of \cref{thm:bands}.

\subsection{Spectral and form identities}
For $g=\Hnu f$ with bounded support, $f\in D(L_\nu)$ and
$L_\nu f=\Hnu(k^2g)$. The Bessel equation gives, on each compact
subinterval of $(0,\infty)$,
\begin{equation}\label{eq:ode}
             -f''+\frac{\nu^2-1/4}{r^2}f=L_\nu f .
\end{equation}
For smooth spectral data away from zero this follows by differentiation;
for general bounded spectral support approximate in the graph norm of
$L_\nu$ and test against functions supported away from zero.
For $\nu\ge0$ the spectral realization is the Friedrichs one~\cite{EK}.
At $\nu=0$ the form on $C_c^\infty(\Rp)$ has the identity
\begin{equation}\label{eq:critical-form}
 \int_0^\infty\!\left(|f'|^2-\frac{|f|^2}{4r^2}\right)\dd r
       =\int_0^\infty r\left|\left(\frac f{\sqrt r}\right)'\right|^2\dd r .
\end{equation}
This follows by expanding $f=\sqrt r\,v$ and integrating the cross
term. The right side is used in taking the form closure; separate
finiteness of the two terms on the left is not imposed. In particular
a constant regular branch $v$ near zero admits logarithmic cutoffs on
$(\varepsilon^2,\varepsilon)$ at an energy cost
$O(1/|\log\varepsilon|)$, whereas $v=\log r$ has infinite local energy.

\subsection{\texorpdfstring{{A Logvinenko--Sereda inequality uniform in the Bessel order}}{A Logvinenko--Sereda inequality uniform in the Bessel order}}

To prove \cref{thm:low}, we adapt Kovrijkine's proof of
	Theorem~$2'$ in~\cite{Kovrijkine}, which combines Taylor
	approximation with a Remez inequality. The key point is to keep
	the estimates uniform in the Bessel order $\nu$.

\begin{proof}[Proof of \cref{thm:low}]
We first show how the support condition on $\Hnu f$
controls the derivatives of $v$.
Write $p=\nu+1/2$ and $f=\Hnu g$, initially with
$g\in C_c^\infty(0,B)$. Set
\[
 D_\nu=\partial_r-\frac{p}{r},\qquad
 D_\nu^{[0]}=\mathrm{Id},\qquad
 D_\nu^{[m+1]}=D_{\nu+m}D_\nu^{[m]}\quad(m\ge0).
\]
We use the Bernstein estimate from the proof of
\cite[Proposition~2.1]{GJ}, expressed in our Hankel normalization. Their derivative $D=(2r)^{-1}\partial_r$ is related
to ours by
\[
 D_\nu^{[m]}(r^p u)=2^m r^{p+m}D^m u.
\]
With $k=2\pi y$ in their frequency variable, the order-raising
identity in the proof of \cite[Proposition~2.1]{GJ} reads
\[
 D_\nu^{[m]}f=(-1)^m\mathcal H_{\nu+m}(k^m g).
\]
For $\nu=-1/2$, the first differentiation follows from the explicit
formulas for $J_{-1/2}$ and $J_{1/2}$, and all subsequent orders
lie in the range of the cited identity. Thus, by Hankel unitarity
and the support of $g$,
\begin{equation}\label{eq:bern}
 \norm{D_\nu^{[m]}f}_2=\norm{k^m g}_2\le B^m\norm f_2.
\end{equation}
We use \eqref{eq:bern} to control the sum of the squared
$L^2$ norms of the Taylor remainders.

\emph{\textbf{Taylor expansion at the right endpoint.}}
Since $E$ is $(L,\gamma)$-thick, we partition the half-line into
intervals $I_j=[jL,(j+1)L]$ of length $L$, $j=0,1,\ldots$, and set
\[
 W_j=I_j\cup I_{j+1},\qquad b_j=(j+2)L,\qquad F_j=E\cap I_{j+1}.
\]
Thus $b_j$ is the right endpoint of $W_j$, and thickness gives
$|F_j|\ge\gamma L$ for every $j$.

For $s>0$, define $v(s)=(2s)^{-p/2}f(\sqrt{2s})$, so that $f(r)=r^p v(r^2/2)$ for every $r>0$. Since $p=\nu+1/2$, we obtain by the chain rule, for every
integer $\ell\ge0$,
\[
 D_{\nu+\ell}\bigl(r^{p+\ell}v^{(\ell)}(r^2/2)\bigr)
 =r^{p+\ell+1}v^{(\ell+1)}(r^2/2).
\]
Hence, by induction, $D_\nu^{[m]}f(r)=r^{p+m}v^{(m)}(r^2/2)$.

Fix an integer $m\ge1$. We expand $v$ at $b_j^2/2$, the image of
the right endpoint of $W_j$ under the change of variables $s=r^2/2$.
For $0<s\le b_j^2/2$, we apply Taylor's formula with integral
remainder to obtain
\[
 v(s)
 =\underbrace{\sum_{\ell=0}^{m-1}
   \frac{v^{(\ell)}(b_j^2/2)}{\ell!}
   \left(s-\frac{b_j^2}{2}\right)^\ell}_{=:P_j(s)}
 +\frac{(-1)^m}{(m-1)!}
   \int_s^{b_j^2/2}(\sigma-s)^{m-1}v^{(m)}(\sigma)\,\dd\sigma.
\]
Set $Q_j(r)=r^pP_j(r^2/2)$. For $r\in W_j$ with $r>0$, evaluate
the expansion at $s=r^2/2$ and multiply by $r^p$. Substituting
$\sigma=t^2/2$ in the remainder and using
$v^{(m)}(t^2/2)=t^{-p-m}D_\nu^{[m]}f(t)$, we obtain
\[
 \begin{aligned}
 |f(r)-Q_j(r)|
 &\le \frac{1}{(m-1)!}\int_r^{b_j}
      \left(\frac rt\right)^p
      \left(\frac{t^2-r^2}{2t}\right)^{m-1}
      |D_\nu^{[m]}f(t)|\,\dd t\\
 &\le \frac{1}{(m-1)!}\int_r^{b_j}
      (t-r)^{m-1}|D_\nu^{[m]}f(t)|\,\dd t .
 \end{aligned}
\]
The choice of the right endpoint ensures that $r\le t\le b_j$.
Hence $(r/t)^p\le1$ for every $p=\nu+1/2\ge0$, and
$(t^2-r^2)/(2t)=(t-r)(t+r)/(2t)\le t-r$.

Since $|W_j|=2L$, we extend $|D_\nu^{[m]}f|$ by zero outside
$W_j$ and apply Young's convolution inequality to get
\[
 \norm{f-Q_j}_{L^2(W_j)}
 \le \left(\int_0^{2L}\frac{s^{m-1}}{(m-1)!}\,\dd s\right)
      \norm{D_\nu^{[m]}f}_{L^2(W_j)}
 =\frac{(2L)^m}{m!}\norm{D_\nu^{[m]}f}_{L^2(W_j)}.
\]
The intervals $W_j$ have overlap at most two almost everywhere.
Squaring and summing over $j$, then using
$\norm{D_\nu^{[m]}f}_2\le B^m\norm f_2$, we conclude that
\begin{equation}\label{eq:sum-rem}
 \left(\sum_j\norm{f-Q_j}_{L^2(W_j)}^2\right)^{1/2}
 \le \sqrt{2}\,\frac{(2LB)^m}{m!}\norm f_2 .
\end{equation}

\emph{\textbf{Propagation from $F_j\subset I_{j+1}$ to $I_j$.}}
We use the polynomial case of Kovrijkine's Remez inequality
\cite[Lemma~3]{Kovrijkine}. Taking a single frequency equal to zero
and the Lebesgue exponent equal to two, we obtain
\[
 \|q\|_{L^2(W)}
 \le \left(\frac{C|W|}{|F|}\right)^{s+1/2}
      \|q\|_{L^2(F)}
\]
for every complex polynomial $q$ of degree at most $s$ and every
measurable subset $F$ of an interval $W$ with $|F|>0$. Here
$C\ge1$ is an absolute constant.

Since $P_j$ has degree at most $m-1$, the polynomial
$q_j(r)=P_j(r^2/2)$ has degree at most $2m-2$. Applying the
preceding estimate with $W=W_j$ and $F=F_j$, and recalling that
$|W_j|=2L$ and $|F_j|=|E\cap I_{j+1}|\ge\gamma L$, we obtain
\[
 \|q_j\|_{L^2(I_j)}
 \le \|q_j\|_{L^2(W_j)}
 \le A_m\|q_j\|_{L^2(F_j)},\qquad
 A_m=\left(\frac{2C}{\gamma}\right)^{2m-3/2}.
\]
To pass from $q_j$ to $Q_j(r)=r^p q_j(r)$, let $a_j=(j+1)L$
be the common endpoint of $I_j$ and $I_{j+1}$. Since $p\ge0$
and $F_j\subset I_{j+1}$, we have $r^p\le a_j^p$ on $I_j$
and $r^p\ge a_j^p$ on $F_j$. Consequently,
\[
 \|Q_j\|_{L^2(I_j)}
 \le a_j^p\|q_j\|_{L^2(I_j)}
 \le A_m a_j^p\|q_j\|_{L^2(F_j)}
 \le A_m\|Q_j\|_{L^2(F_j)}.
\]
In particular, this comparison is uniform in $p=\nu+1/2$.

\emph{\textbf{Summation and choice of the degree.}}
Since $I_j,F_j\subset W_j$, by the triangle inequality and the
preceding estimate for $Q_j$, we have
\[
 \begin{aligned}
 \|f\|_{L^2(I_j)}
 &\le \|f-Q_j\|_{L^2(I_j)}+A_m\|Q_j\|_{L^2(F_j)}\\
 &\le \|f-Q_j\|_{L^2(I_j)}+A_m\|f\|_{L^2(F_j)}
      +A_m\|f-Q_j\|_{L^2(F_j)}\\
 &\le A_m\|f\|_{L^2(F_j)}
      +(1+A_m)\|f-Q_j\|_{L^2(W_j)}.
 \end{aligned}
\]
The intervals $I_j$ partition the half-line up to endpoints, and
the sets $F_j\subset E$ are pairwise disjoint up to endpoints.
Taking the $\ell^2$ norm over $j$ and applying \eqref{eq:sum-rem},
we obtain
\[
 \begin{aligned}
 \|f\|_2
 &\le A_m\|\one_E f\|_2
      +(1+A_m)
       \left(\sum_j\|f-Q_j\|_{L^2(W_j)}^2\right)^{1/2}\\
 &\le A_m\|\one_E f\|_2
      +\sqrt{2}(1+A_m)\frac{(2LB)^m}{m!}\|f\|_2.
 \end{aligned}
\]
It remains to choose $m$ so that the factorial in the
remainder compensates for the growth of $A_m$.
Set $D_\gamma=2C/\gamma$, with $C\ge1$ as in the polynomial
estimate above. Since $D_\gamma\ge2$ and $A_m=D_\gamma^{2m-3/2}$,
\[
 \sqrt{2}(1+A_m)\le 2\sqrt{2}\,D_\gamma^{2m-3/2}
 \le D_\gamma^{2m}\qquad(m\ge1).
\]
We may therefore take $b_\gamma=D_\gamma^2$. Taking
\[
 m=\max\{1,\lceil 4e b_\gamma LB\rceil\}
\]
and using $m!\ge(m/e)^m$, we obtain
\[
 \sqrt{2}(1+A_m)\frac{(2LB)^m}{m!}
 \le \left(\frac{2e b_\gamma LB}{m}\right)^m
 \le 2^{-m}\le\frac12.
\]
Absorbing this term into the left-hand side yields
$\|f\|_2\le2A_m\|\one_E f\|_2$.
Since $m\le1+4eD_\gamma^2LB$ and
$\log D_\gamma\le C'\log(2/\gamma)$, we obtain
\[
 \|f\|_2\le
 \exp\!\bigl(C''(1+\gamma^{-2}LB)\log(2/\gamma)\bigr)
 \|\one_E f\|_2
\]
with an absolute constant $C''$. This gives the stated bound with
$c_\gamma=C''\gamma^{-2}\log(2/\gamma)$.

Finally, for arbitrary $g\in L^2(0,B)$, choose
$g_n\in C_c^\infty(0,B)$ converging to $g$ in $L^2(0,B)$,
and extend these functions by zero to the half-line.
By Hankel unitarity, $f_n=\Hnu g_n$ converges to $f=\Hnu g$
in $L^2(0,\infty)$, and hence $\one_E f_n\to\one_E f$ in $L^2$.
Passing to the limit, we obtain the estimate for all spectral data.
\end{proof}

\section{Proof of the uniform energy-window inequality}\label{sec:core}
In this section we prove \cref{thm:bands}. By \cref{thm:low}, it suffices
to control windows whose center tends to infinity. The required estimate
must hold even when the order varies with the center.

\begin{proposition}[High energies]\label{prop:high}
	There exist absolute constants $C_0,C_1>0$ such that, for
	$\kappa=L^2\delta$ and $H=(1+\kappa)\gamma^{-3/2}$, every
	$(L,\gamma)$-thick set $E$ and every $\nu\ge-1/2$ satisfy
	\[
	LR\ge C_0 H,\quad \supp\Hnu f\subset I_{R^2,\delta}
	\quad\Longrightarrow\quad
	\norm f_2\le \exp\!\big(C_1 H\log(2/\gamma)\big)\norm{\one_E f}_2 .
	\]
\end{proposition}

\begin{proof}[Proof of \cref{thm:bands}]
	Write $R=\sqrt\lambda$ and use the notation of \Cref{prop:high}.
	For $LR\ge C_0H$, we obtain the high-energy estimate
		from Proposition~\ref{prop:high}.
Otherwise, we take $B=\sqrt{\lambda+\delta}$.
	Then we have $I_{\lambda,\delta}\subset[0,B]$
	and $LB\le C_0H+\sqrt{\kappa}\le(C_0+1)H$.
	
	Applying the quantitative bound established in the
		proof of Theorem~\ref{thm:low}, we get
	\[
	\norm f_2\le
	\exp\!\bigl(C(1+\gamma^{-2}LB)\log(2/\gamma)\bigr)\norm{\one_E f}_2.
	\]
	Since $LB\le(C_0+1)H$ and
	$\gamma^{-2}H=(1+\kappa)\gamma^{-7/2}\ge1$,
	we can bound the low-energy exponent by
	$C'(1+\kappa)\gamma^{-7/2}\log(2/\gamma)$.
	Since $\gamma^{-3/2}\le\gamma^{-7/2}$, we obtain
		the same bound in the high-energy case.
	Squaring both estimates and enlarging the absolute
		constant, we obtain the claimed choice of $K$.
\end{proof}

It remains to prove \Cref{prop:high}. For this purpose, we first
establish several auxiliary lemmas to estimate how much of the
$L^2$ mass of a spectral-window function can lie in a given interval.

\subsection{Auxiliary lemmas}\label{sec:kernels}

The main goal of this subsection is the interval mass estimate in
\Cref{lem:trace} below. In the proof of \Cref{prop:high}, we will
apply this estimate near the origin and near the turning point of
the radial equation. To prove \Cref{lem:trace}, we first establish
a bound for the Hankel kernel that is uniform in the order $\nu$.

\begin{lemma}\label{lem:bessel}
For $\nu\ge0$, $x>0$ and $x\ne\nu$,
\begin{equation}\label{eq:bessel}
 x|J_\nu(x)|^2\le C\left(1+\sqrt{\frac{x}{|x-\nu|}}\right).
\end{equation}
For $-1/2\le\nu\le0$ one also has $x|J_\nu(x)|^2\le C$ for all $x>0$. Here the constant is absolute.
\end{lemma}
Before proving \Cref{lem:bessel}, we recall van der Corput's lemma for one-dimensional oscillatory integrals \cite[Chapter~VIII, Proposition~2, p.~332]{Stein1993}.

\begin{lemma}[van der Corput's lemma]
\label{lem:van-der-corput}
Let $k\ge1$ be an integer, and let $\psi$ be a smooth real-valued
function on $[a,b]$ such that $|\psi^{(k)}(t)|\ge1$ for every
$t\in[a,b]$. When $k=1$, assume in addition that $\psi'$ is monotone.
Then, for every $\lambda>0$,
\[
 \left|\int_a^b e^{i\lambda\psi(t)}\,\dd t\right|
 \le C_k\lambda^{-1/k},
\]
where $C_k$ depends only on $k$.
\end{lemma}

In the proof below, we apply \Cref{lem:van-der-corput} with
$\psi=\phi/s$ and $\lambda=s$ whenever $|\phi^{(k)}|\ge s>0$.
Under the same monotonicity assumption when $k=1$, this gives
\[
 \left|\int_a^b e^{i\phi(t)}\,\dd t\right|\le C_k s^{-1/k}.
\]

\begin{proof}[Proof of \Cref{lem:bessel}]
	For $0<x\le2$, using the power series for $J_\nu$
		\cite[Appendix~B.2, (5), and Appendix~B.9]{Grafakos}
		and the bound $\nu+j\ge1/2$ for $j\ge1$, we obtain
	\[
	|J_\nu(x)|
	\le \frac{(x/2)^\nu}{\Gamma(\nu+1)}
	\sum_{m=0}^\infty \frac{(x^2/2)^m}{m!}
	= \frac{(x/2)^\nu}{\Gamma(\nu+1)}e^{x^2/2}.
	\]
	Since $1/\Gamma(\nu+1)$ is bounded for $\nu\ge-1/2$ and
	$e^{x^2/2}\le e^2$, it follows that
	\[
	x|J_\nu(x)|^2
	\le Cx(x/2)^{2\nu}
	=2C(x/2)^{1+2\nu}\le 2C,
	\]
where we have used $x/2\le1$ and $1+2\nu\ge0$
		in the last inequality.
	
	For $x\ge2$, by Schl\"afli's integral representation
		\cite[(4), p.~176]{Watson1944}, we have
	\[
	J_\nu(x)
	=\frac{1}{\pi}\int_0^\pi \cos(\nu t-x\sin t)\,\dd t
	-\frac{\sin(\pi\nu)}{\pi}
	\int_0^\infty e^{-x\sinh t-\nu t}\,\dd t .
	\]
	For $\nu\ge0$, we first estimate the second term in Schl\"afli's
	formula. Since $\sinh t\ge t$ for $t\ge0$ and $x\ge2$, we have
	\[
	x\sinh t+\nu t\ge (x+\nu)t.
	\]
	Thus, using $|\sin(\pi\nu)|\le1$ and $x+\nu>0$, we obtain
	\[
	\left|\frac{\sin(\pi\nu)}{\pi}
	\int_0^\infty e^{-x\sinh t-\nu t}\,\dd t\right|
	\le \frac{1}{\pi}\int_0^\infty e^{-(x+\nu)t}\,\dd t
	=\frac{1}{\pi(x+\nu)}.
	\]
	
	We now estimate the first term in Schl\"afli's formula. Set
	$\phi(t)=\nu t-x\sin t$, so that
	\[
	\phi'(t)=\nu-x\cos t,\qquad
	\phi''(t)=x\sin t,\qquad
	\phi'''(t)=x\cos t.
	\]
	On $[0,\pi/4]$ we have $\phi'''\ge x/\sqrt2$, and on
	$[\pi/4,3\pi/4]$ we have $\phi''\ge x/\sqrt2$. On $[3\pi/4,\pi]$,
	$\phi'$ is nondecreasing and satisfies $\phi'\ge x/\sqrt2$ since
	$\nu\ge0$. Applying \Cref{lem:van-der-corput} with $s=x/\sqrt{2}$ and
	$k=3,2,1$ on the three intervals, respectively, we obtain
	\[
	\left|\int_0^\pi \cos\phi(t)\,\dd t\right|
	\le C\bigl(x^{-1/3}+x^{-1/2}+x^{-1}\bigr)
	\le Cx^{-1/3}\qquad (x\ge2).
	\]
	Together with the bound for the second term, this yields
	$|J_\nu(x)|\le Cx^{-1/3}$. Thus, whenever
	$0<|x-\nu|\le x^{1/3}$, we have
	\[
	x|J_\nu(x)|^2\le Cx^{1/3}
	\le C\sqrt{\frac{x}{|x-\nu|}}.
	\]
	This proves \eqref{eq:bessel} when $0<|x-\nu|\le x^{1/3}$.
	
	We next prove \eqref{eq:bessel} for $\nu\ge0$ and
	$h:=|x-\nu|\ge x^{1/3}$. Since $h^3\ge x$, we have
	$h^{-1}\le(xh)^{-1/4}$.
	
	If $\nu>x$, then $\phi'(t)=\nu-x\cos t\ge h$ on $[0,\pi]$.
	Since $\phi'$ is nondecreasing, we apply the first
		derivative estimate to obtain
	\[
	\left|\int_0^\pi \cos\phi(t)\,\dd t\right|\le Ch^{-1}.
	\]
	The second term in Schl\"afli's formula is also $O(h^{-1})$, since
	$x+\nu\ge h$. Thus we have
	$|J_\nu(x)|\le C(xh)^{-1/4}$.
	
	If $x>\nu$, the phase has a stationary point at
	$t_0=\arccos(\nu/x)\in(0,\pi/2]$. We split the integral at
	$t_0/2$ and $3\pi/4$. On $[0,t_0/2]$,
we use the concavity of cosine on $[0,t_0]$ to get
	\[
	|\phi'(t)|\ge x\bigl(\cos(t_0/2)-\cos t_0\bigr)
	\ge \tfrac{x}{2}(1-\cos t_0)=\tfrac h2.
	\]
	On $[t_0/2,3\pi/4]$, we have
	$\sin t\ge\sin(t_0/2)=\sqrt{h/(2x)}$, so
	$\phi''(t)=x\sin t\ge\sqrt{xh/2}$.
	On $[3\pi/4,\pi]$, $\phi'$ is nondecreasing and
	$\phi'\ge x/\sqrt2$. Applying \Cref{lem:van-der-corput} again,
	with $k=1$ on the two outer intervals and $k=2$ on the middle
	interval, we obtain
	\[
	\left|\int_0^\pi \cos\phi(t)\,\dd t\right|
	\le C\bigl(h^{-1}+(xh)^{-1/4}+x^{-1}\bigr)
	\le C(xh)^{-1/4},
	\]
	where in the last inequality we have used
	$x^{-1}\le h^{-1}$ and $h^{-1}\le(xh)^{-1/4}$, since
	$h\le x$ and $h^3\ge x$.
	The second term in Schl\"afli's formula is $O(x^{-1})$, so
	$|J_\nu(x)|\le C(xh)^{-1/4}$ as well. In both cases we obtain
	\[
	x|J_\nu(x)|^2\le Cx(xh)^{-1/2}
	=C\sqrt{\frac{x}{|x-\nu|}},
	\]
	which proves \eqref{eq:bessel} in the remaining range.
	
	Finally, suppose $-1/2\le\nu\le0$ and $x\ge2$. On $[0,\pi/4]$
	we have $\phi'\le-x/\sqrt2$, while on $[3\pi/4,\pi]$ we have
	$\phi'\ge x/\sqrt2-1/2\ge x/4$. Since $\phi'$ is monotone on
	$[0,\pi]$, we may apply \Cref{lem:van-der-corput} with $k=1$
	on both outer intervals.
	On the middle interval $[\pi/4,3\pi/4]$, we have
	$\phi''(t)=x\sin t\ge x/\sqrt2$, so
	we apply the same lemma with $k=2$.
		Summing the three estimates, we obtain
	\[
	\left|\int_0^\pi \cos\phi(t)\,\dd t\right|
	\le C\bigl(x^{-1}+x^{-1/2}+x^{-1}\bigr)
	\le Cx^{-1/2}.
	\]
	Moreover, using $\sinh t\ge t$, we get
	\[
	\int_0^\infty e^{-x\sinh t-\nu t}\,\dd t
	\le \int_0^\infty e^{-(x-1/2)t}\,\dd t
	=\frac{1}{x-1/2}.
	\]
	Hence $|J_\nu(x)|\le Cx^{-1/2}$ for $x\ge2$, uniformly in
	$-1/2\le\nu\le0$. Together with the estimate for $0<x\le2$,
	this proves $x|J_\nu(x)|^2\le C$ for all $x>0$ in this range
	of orders.
\end{proof}
We now use the uniform kernel bound in \Cref{lem:bessel} to estimate the $L^2$ mass of a spectral-window function on a given interval.
\begin{lemma}\label{lem:trace}
Let $R^2\ge2\delta$, $\nu\ge-1/2$ and $\supp\Hnu f\subset I_{R^2,\delta}$.
For every interval $J\subset[0,B]$ of length $w$,
\begin{equation}\label{eq:trace}
 \int_J |f(r)|^2\dd r\le
       \frac{C\delta}{R}(w+\sqrt{Bw})\norm f_2^2 .
\end{equation}
In particular $\int_0^B|f|^2\le C\delta B\norm f_2^2/R$.
\end{lemma}
\begin{proof}
	Write $\widehat f=\Hnu f$. By the support assumption and Hankel
	inversion, for almost every $r>0$ we have
	\[
	f(r)=\int_{I_{R^2,\delta}}
	\sqrt{rk}\,J_\nu(rk)\widehat f(k)\dd k .
	\]
	Applying Cauchy--Schwarz in $k$ and using the unitarity of $\Hnu$,
	we obtain
	\[
	|f(r)|^2
	\le \left(\int_{I_{R^2,\delta}}rk|J_\nu(rk)|^2\dd k\right)
	\left(\int_{I_{R^2,\delta}}|\widehat f(k)|^2\dd k\right)
	=\norm f_2^2\int_{I_{R^2,\delta}}rk|J_\nu(rk)|^2\dd k .
	\]
	Integrating over $J$ and applying Tonelli's theorem, we get
	\[
	\int_J|f(r)|^2\dd r
	\le \norm f_2^2\int_{I_{R^2,\delta}}
	\left(\int_J rk|J_\nu(rk)|^2\dd r\right)\dd k .
	\]
	It therefore suffices to bound the inner integral uniformly in
	$k\in I_{R^2,\delta}$ and $\nu\ge-1/2$.
	
	Suppose first that $\nu\ge0$. Since $R^2\ge2\delta$, every
	$k\in I_{R^2,\delta}$ is positive. Applying \eqref{eq:bessel}
	with $x=rk$ and using $|rk-\nu|=k|r-\nu/k|$, we find
	\[
	rk|J_\nu(rk)|^2
	\le C\left(1+\sqrt{\frac{r}{|r-\nu/k|}}\right)
	\qquad (r>0,\ r\ne\nu/k).
	\]
	For fixed $k$, the right-hand side may be singular
		only at $r_0=\nu/k$. To estimate its integral, we first note that
		for any $r_0\in\mathbb R$,
	\[
	\int_J |r-r_0|^{-1/2}\dd r\le4\sqrt w.
	\]
	Indeed, we consider separately the parts of $J$
		to the left and right of $r_0$. On each nonempty part, we make
		the change of variables $t=|r-r_0|$ and obtain an interval
		of length at most $w$ in $[0,\infty)$.
	Since $t^{-1/2}$ is decreasing, we can bound the
		integral over each part by
	$\int_0^w t^{-1/2}\dd t=2\sqrt w$. Thus, using $r\le B$ on $J$,
	we obtain
	\[
	\int_J rk|J_\nu(rk)|^2\dd r
	\le Cw+C\sqrt B\int_J|r-\nu/k|^{-1/2}\dd r
	\le C\bigl(w+\sqrt{Bw}\bigr).
	\]
	For $-1/2\le\nu<0$, we use the bound
		$rk|J_\nu(rk)|^2\le C$ to obtain the simpler estimate
	$\int_J rk|J_\nu(rk)|^2\dd r\le Cw$.
	Hence the preceding estimate holds uniformly
		for all $\nu\ge-1/2$.
	
	Finally, by \eqref{eq:width}, we have
	\[
	|I_{R^2,\delta}|
	=\sqrt{R^2+\delta}-\sqrt{R^2-\delta}
	=\frac{2\delta}{\sqrt{R^2+\delta}+\sqrt{R^2-\delta}}
	\le\frac{2\delta}{R}.
	\]
	Multiplying the uniform bound for the inner integral by this length
	yields \eqref{eq:trace}.
	Taking $J=[0,B]$, we have $w=B$ and
		$w+\sqrt{Bw}=2B$, which proves the last assertion.
\end{proof}
\subsection{The equation for a spectral-window function and two local estimates}
The proof of the high-energy estimate relies on the oscillatory behavior of spectral-window functions and on quantitative local unique continuation. To see how these properties arise, we first write down the differential equation satisfied by a spectral-window function.

Let $\nu\ge-1/2$, $\delta>0$, and $R^2\ge2\delta$. Suppose that
$f\in L^2(0,\infty)$ satisfies
$\supp\Hnu f\subset I_{R^2,\delta}$. We first write down the
differential equation satisfied by $f$. Set
\[
 \widehat f=\Hnu f,\qquad
 a=\nu^2-\tfrac14,\qquad
 q(r)=R^2-\frac{a}{r^2}\quad(r>0).
\]
Since $I_{R^2,\delta}$ is a compact subinterval of $(0,\infty)$,
the function $\widehat f$ belongs to $L^1$ as well as $L^2$.
We use the representative of $f$ given by Hankel inversion,
\[
 f(r)=\int_{I_{R^2,\delta}}
       \sqrt{rk}\,J_\nu(rk)\widehat f(k)\dd k,
 \qquad r>0.
\]
For every $0<r_0<r_1<\infty$, the kernel and each of its
$r$-derivatives are bounded on
$[r_0,r_1]\times I_{R^2,\delta}$. We may therefore differentiate
under the integral sign to obtain $f\in C^\infty((0,\infty))$.

Bounded spectral support also gives $k^2\widehat f\in L^2$, so
$f\in D(L_\nu)$ by \eqref{intro:operator}. Set $h=(L_\nu-R^2)f$.
By the differential expression for $L_\nu$, the smooth representative
of $h$ on $(0,\infty)$ is given by
\begin{equation}\label{eq:def}
 h(r)=-f''(r)+\left(\frac{a}{r^2}-R^2\right)f(r)
     =-f''(r)-q(r)f(r),\qquad r>0.
\end{equation}
Thus \eqref{eq:def} holds in the classical sense at every $r>0$.
Moreover, Hankel unitarity and the window condition give
\begin{equation}\label{eq:con}
 \norm h_2
 =\norm{(k^2-R^2)\widehat f}_2
 \le\delta\norm f_2.
\end{equation}

Equation~\eqref{eq:def} is a special case of the inhomogeneous
Sturm--Liouville equation $u''+qu=g$ on $(0,\infty)$, with $u=f$
and $g=-h$. Where $q>0$, the local wave number of the homogeneous
equation is $\sqrt q$. A point at which $q$ changes sign is a turning
point.

We first use the quantitative Cauchy uniqueness estimate of
Malinnikova and Zhu \cite[Lemma~2]{MZ} for elliptic equations with
bounded potential to prove the following quantitative unique
continuation estimate on intervals where $q$ is bounded.
For a related estimate for functions with compact Fourier support,
see Bourgain and Dyatlov \cite[Lemma~3.2]{BourgainDyatlov2018}.
\begin{lemma}
\label{lem:bounded-family}
Let $f$, $q$, $R$, and $\delta$ be as above, and let
$E\subset(0,\infty)$ be $(1,\gamma)$-thick. For $i=0,1,\ldots$,
write
\[
 I_i=[i,i+1],\qquad z_i=i+\tfrac12,\qquad J_i=(z_i-5,z_i+5).
\]
Let $\mathcal B$ be any set of indices such that, for every
$i\in\mathcal B$, $z_i>5$ and
\[
 |q(r)|\le M\qquad(r\in J_i)
\]
for some common $M\ge0$. There are an absolute constant $C$ and
an exponent $0<\theta=\theta(\gamma)<1$ with
$\theta^{-1}\le C\log(2/\gamma)$ such that
\begin{equation}\label{eq:bounded-sum}
 \sum_{i\in\mathcal B}\norm f_{L^2(I_i)}^2
 \le \exp\!\bigl(C\sqrt{1+M+\delta}\bigr)
      \norm{\one_E f}_2^{2\theta}\norm f_2^{2(1-\theta)}.
\end{equation}
\end{lemma}

\begin{proof}
	To apply the quantitative Cauchy uniqueness estimate of Malinnikova
	and Zhu \cite[Lemma~2]{MZ}, we follow the spectral construction of
	Su, Sun and Yuan \cite{SSY} and use the Hankel spectral representation
	of $L_\nu$ to extend $f$ to a solution of an elliptic equation.
	We center the spectral parameter at $R^2$ so that the growth estimate
	for the extension is independent of the location of the energy window.
	
	Set $\mu=M+\delta+1$. For $r>0$ and $y\in\R$, we define
	\[
	U(r,y)=\Hnu^{-1}\!\left[
	\cosh\!\left(y\sqrt{k^2-R^2+\mu}\right)\widehat f(k)
	\right](r).
	\]
	Since $\widehat f$ is supported in $I_{R^2,\delta}$, we have
	\[
	0<\mu-\delta\le k^2-R^2+\mu\le\mu+\delta
	\]
	on the support of $\widehat f$.
	Set $a(k)=k^2-R^2+\mu$. Since $a(k)$ is bounded on the support of
	$\widehat f$, the multiplier $\cosh(y\sqrt{a(k)})$ and its first two
	derivatives with respect to $y$ are uniformly bounded there for $y$
	in any bounded interval. We may therefore differentiate twice under
	the inverse Hankel transform in $L^2(\Rp)$. Using
	\[
	\partial_y^2\cosh(y\sqrt{a(k)})
	=a(k)\cosh(y\sqrt{a(k)}),
	\]
	we obtain
	\[
	\partial_y^2 U(\cdot,y)
	=\Hnu^{-1}\!\left[
	(k^2-R^2+\mu)\,\Hnu U(\cdot,y)
	\right]
	=(L_\nu-R^2+\mu)U(\cdot,y),
	\]
	where the last equality follows from the spectral identity
	$\Hnu(L_\nu g)(k)=k^2(\Hnu g)(k)$. As in the derivation of
	\eqref{eq:def}, we may differentiate with respect to $r$ on compact
	subintervals of $(0,\infty)$ since $\widehat f$ has compact support.
	Recalling that $L_\nu=-\partial_r^2+(\nu^2-\tfrac14)/r^2$ and
	$q(r)=R^2-(\nu^2-\tfrac14)/r^2$, we see that $U$ is a classical
	solution of the following Cauchy problem on $(0,\infty)\times\R$:
	\begin{equation}\label{eq:lift}
		-\Delta_{r,y}U+(\mu-q(r))U=0,\qquad
		U(r,0)=f(r),\qquad \partial_yU(r,0)=0.
	\end{equation}
	Moreover, by the unitarity of $\Hnu$, we have, for every $y\in\R$,
	\begin{equation}\label{eq:lift-norm}
		\norm{U(\cdot,y)}_2
		\le \cosh\!\left(|y|\sqrt{\mu+\delta}\right)\norm f_2 .
	\end{equation}
	
	Now fix $i\in\mathcal B$ and denote by $B_{s,i}$ the disk of radius
	$s$ centered at $(z_i,0)$. On $J_i\times(-5,5)$ we have
	\[
	1\le\mu-q(r)\le 2M+\delta+1.
	\]
	Since $|E\cap I_i|\ge\gamma$, we may choose a measurable subset
	$F_i\subset E\cap I_i$ such that $|F_i|=\gamma/2$. Then
	$F_i\times\{0\}\subset B_{1,i}$.
	Equation \eqref{eq:lift} is of the form considered in
	\cite[Lemma~2]{MZ}, with $W\equiv0$ and $V(r)=\mu-q(r)$.
	Since $V\ge0$ on $J_i$ and $\partial_yU(r,0)=0$ for $r\in J_i$,
	we may apply \cite[Lemma~2]{MZ} on the square centered at $(z_i,0)$,
	as the estimate is invariant under horizontal translations.
	Taking $F_i\times\{0\}$ as the observation set, we obtain
	\begin{equation}\label{eq:MZ}
		\norm U_{L^2(B_{2,i})}
		\le \exp\!\bigl(C\sqrt{1+M+\delta}\bigr)
		\norm f_{L^2(F_i)}^\theta
		\norm U_{L^2(B_{4,i})}^{1-\theta}
	\end{equation}
	for some $\theta\in(0,1)$ depending only on $\gamma$ and satisfying
	$\theta^{-1}\le C\log(2/\gamma)$. Since $|F_i|=\gamma/2$, we may
	take the same $\theta$ for all $i\in\mathcal B$.
	For complex-valued $U$, we apply the estimate separately to its
	real and imaginary parts and combine the two squared estimates
	by H\"older's inequality.
	
	We next estimate the trace of $U$ on $I_i$ in terms of its
	$L^2$ norm on $B_{2,i}$. By \eqref{eq:lift}, we have
	\[
	\Delta |U|^2=2|\nabla U|^2+2(\mu-q)|U|^2\ge0
	\qquad\text{on }J_i\times(-5,5).
	\]
	Fix $r\in I_i$ and let $D_r=B_1((r,0))$. Since $z_i$ is the midpoint
	of $I_i$ and $|I_i|=1$, we have $|r-z_i|\le 1/2$ and hence
	$D_r\subset B_{2,i}$. Applying the mean-value inequality to the
	subharmonic function $|U|^2$ on $D_r$ and using $|D_r|=\pi$, we get
	\[
	\begin{aligned}
		|f(r)|^2= |U(r,0)|^2 \le \frac{1}{\pi}\int_{D_r}|U(s,y)|^2\,\dd s\,\dd y \le \frac{1}{\pi}\int_{B_{2,i}}|U(s,y)|^2\,\dd s\,\dd y
		= \frac{1}{\pi}\norm{U}_{L^2(B_{2,i})}^2 .
	\end{aligned}
	\]
	Since the right-hand side is independent of $r$ and $|I_i|=1$,
	integrating over $I_i$, we obtain
	\[
	\norm{f}_{L^2(I_i)}^2
	\le \frac{1}{\pi}\norm{U}_{L^2(B_{2,i})}^2 .
	\]
	Combining this estimate with \eqref{eq:MZ} and using
	$F_i\subset E\cap I_i$, we have
	\[
	\norm f_{L^2(I_i)}^2\le \exp\!\bigl(C\sqrt{1+M+\delta}\bigr)
	\norm f_{L^2(E\cap I_i)}^{2\theta}
	\norm U_{L^2(B_{4,i})}^{2(1-\theta)} .
	\]
	
	Since the disks $B_{4,i}$ have overlap at most nine and are contained
	in $(0,\infty)\times(-4,4)$, it follows from \eqref{eq:lift-norm} that
	\[
	\begin{aligned}
		\sum_{i\in\mathcal B}\|U\|_{L^2(B_{4,i})}^2
		&=\int_{-4}^4\int_0^\infty
		|U(r,y)|^2\sum_{i\in\mathcal B}\mathbf 1_{B_{4,i}}(r,y)\,\dd r\,\dd y\\
		&\le 9\int_{-4}^4\norm{U(\cdot,y)}_2^2\dd y
		\le 72\cosh^2\!\left(4\sqrt{\mu+\delta}\right)\norm f_2^2.
	\end{aligned}
	\]
	Moreover, since the interiors of the intervals $I_i$ are pairwise
	disjoint, we have
	\[
	\sum_{i\in\mathcal B}\norm f_{L^2(E\cap I_i)}^2
	\le\norm{\one_E f}_2^2.
	\]
	Finally, summing the local estimates and applying H\"older's inequality
	with exponents $1/\theta$ and $1/(1-\theta)$, we obtain
	\eqref{eq:bounded-sum}.
\end{proof}
We next turn to intervals on which $q$ is positive and satisfies $P^2\le q\le DP^2$, and prove a local observability estimate for
the inhomogeneous Sturm--Liouville equation.
\begin{lemma}
\label{lem:prufer}
Let $I$ be an interval of length $L>0$, and let $F\subset I$ be
measurable with $|F|\ge\gamma L$, where $0<\gamma\le1$.
Suppose that $q\in C^1(\overline I)$ is real and monotone and that
\[
 P^2\le q(r)\le DP^2\qquad(r\in I)
\]
for some $P>0$ and $D\ge1$ with $PL\ge1$.
Every $u\in H^2(I)$ satisfying $u''+qu=g$ obeys
\begin{equation}\label{eq:osc}
 \norm u_{L^2(I)}
 \le C_D\gamma^{-3/2}
 \left(\norm u_{L^2(F)}+\frac LP\norm g_{L^2(I)}\right).
\end{equation}
\end{lemma}

\begin{proof}
	First let $v$ be a nonzero real solution of $v''+qv=0$ on $I$.
	By uniqueness for the initial value problem, $v$ and $v'$ cannot
	vanish at the same point. We may therefore introduce the Pr\"ufer
	variables as in \cite[Section~5.5]{TeschlODE2012}, with $p=1$,
	by writing
	\[
	v=\rho\sin\theta,\qquad v'=\rho\cos\theta,\qquad
	\rho=(v^2+v'^2)^{1/2}>0.
	\]
	Here $\theta$ is a continuously differentiable choice of the angle
	of $(v',v)$ on $I$. Differentiating this angle and using the
	equation for $v$, we obtain
	\[
	\theta'
	=\frac{v'^2-vv''}{v'^2+v^2}
	=\cos^2\theta+q\sin^2\theta>0.
	\]
	In particular, $\theta$ is strictly increasing, and the zeros of
	$v$ occur precisely when $\theta\in\pi\mathbb Z$.
	The main idea is to use the energy to control the variation of
	the amplitude and to estimate the measure of the set where
	$|v|$ is small near its zeros.
	
	We first estimate the number of phase periods on $I$.
	Since $q\le DP^2$, the length of the interval over which $\theta$
	increases from $k\pi$ to $(k+1)\pi$ is at least
	\[
	\int_{k\pi}^{(k+1)\pi}
	\frac{\dd t}{\cos^2 t+DP^2\sin^2 t}
	=2\int_0^\infty\frac{\dd s}{1+DP^2s^2}
	=\frac{\pi}{\sqrt D\,P},
	\]
	where we have used symmetry and the substitution $s=\tan t$ on
	$(0,\pi/2)$. Since $|I|=L$, the range of $\theta$ on $I$ meets
	at most $\sqrt D\,PL/\pi+2$ such periods, including the two
	possible incomplete periods at the endpoints.
	
	We next estimate the total length of the intervals near the zeros
	of $v$. For $0<\eta\le1$, set
	\[
	S_\eta=\{r\in I:P|\sin\theta(r)|<\eta|\cos\theta(r)|\}.
	\]
	Within each phase period, this condition is equivalent to
	$|\tan\theta|<\eta/P$. Since $\theta'\ge\cos^2\theta$, we can
	bound the length of the part of $S_\eta$ in each period by
	\[
	2\int_0^{\arctan(\eta/P)}\frac{\dd t}{\cos^2 t}
	=\frac{2\eta}{P}.
	\]
	Combining this estimate with the bound on the number of periods
	and using $PL\ge1$, we obtain
	\[
	|S_\eta|
	\le \frac{2\eta}{P}
	\left(\frac{\sqrt D\,PL}{\pi}+2\right)
	\le C_D\eta L.
	\]
	
	To estimate $|v|$ outside $S_\eta$, we introduce the energy
	\[
	e=|v'|^2+q|v|^2>0.
	\]
	Using the equation for $v$, we have $e'=q'|v|^2$ and hence
	$|(\log e)'|\le |q'|/q$. By the monotonicity of $q$, we obtain
	\[
	\int_I\frac{|q'|}{q}\,\dd r
	=\log\frac{\sup_I q}{\inf_I q}\le\log D.
	\]
	Thus, writing $e_*=\inf_I e$, we have $\sup_I e\le D e_*$.
	Since $q\ge P^2$, it follows that
	\[
	\int_I |v|^2\,\dd r\le \frac{DL}{P^2}e_*.
	\]
	On $I\setminus S_\eta$, by the definition of $S_\eta$ and the
	Pr\"ufer representation, we have $\eta|v'|\le P|v|$. Hence
	\[
	e=|v'|^2+q|v|^2
	\le P^2(\eta^{-2}+D)|v|^2
	\le (1+D)P^2\eta^{-2}|v|^2.
	\]
	It follows that
	\[
	|v(r)|^2\ge\frac{\eta^2 e_*}{(1+D)P^2}
	\qquad(r\in I\setminus S_\eta).
	\]
	
	We choose $\eta=c_D\gamma$, with $c_D>0$ sufficiently small
	so that $\eta\le1$ and $|S_\eta|\le\gamma L/2$. Then
	$|F\setminus S_\eta|\ge\gamma L/2$, and therefore
	\[
	\int_F|v|^2\,\dd r
	\ge \frac{\gamma L}{2}\,
	\frac{c_D^2\gamma^2 e_*}{(1+D)P^2}
	\ge c'_D\gamma^3\int_I|v|^2\,\dd r.
	\]
	Taking square roots, we obtain \eqref{eq:osc} for real solutions
	of the homogeneous equation. For complex-valued solutions, we
	apply the squared estimate to the real and imaginary parts
	separately and add the resulting inequalities.
	
	We now consider the inhomogeneous equation. Let $a$ be the left
	endpoint of $I$ and let $v$ solve $v''+qv=0$ with $v(a)=u(a)$
	and $v'(a)=u'(a)$. Then $w=u-v$ satisfies
	\[
	w''+qw=g,\qquad w(a)=w'(a)=0.
	\]
	For each $s\in I$, let $K(\cdot,s)$ be the solution of
	\[
	\partial_r^2 K(r,s)+q(r)K(r,s)=0,\qquad
	K(s,s)=0,\qquad \partial_r K(s,s)=1.
	\]
	Its energy
	\[
	e_s(r)=|\partial_r K(r,s)|^2+q(r)|K(r,s)|^2
	\]
	satisfies $e_s(s)=1$. Applying the preceding energy comparison
	to $K(\cdot,s)$ and using $q\ge P^2$, we obtain
	\[
	P^2|K(r,s)|^2\le e_s(r)\le D e_s(s)=D
	\qquad (s\le r,\ r,s\in I).
	\]
	By the variation-of-constants formula with zero initial data,
	we have
	\[
	w(r)=\int_a^r K(r,s)g(s)\,\dd s.
	\]
	Consequently, by the Cauchy--Schwarz inequality, we get
	\[
	\sup_I |w|
	\le \frac{\sqrt D}{P}\int_I |g(s)|\,\dd s
	\le \frac{\sqrt{DL}}{P}\norm g_{L^2(I)}.
	\]
	Since $F\subset I$ and $|I|=L$, it follows that
	\[
	\norm w_{L^2(F)}
	\le \norm w_{L^2(I)}
	\le \frac{\sqrt D\,L}{P}\norm g_{L^2(I)}.
	\]
	
	Finally, applying the homogeneous estimate to $v$ and using
	$u=v+w$, we obtain
	\[
	\begin{aligned}
		\norm u_{L^2(I)}
		&\le \norm v_{L^2(I)}+\norm w_{L^2(I)}\le C_D\gamma^{-3/2}
		\bigl(\norm u_{L^2(F)}+\norm w_{L^2(F)}\bigr)
		+\norm w_{L^2(I)}\\
		&\le C_D\gamma^{-3/2}
		\left(\norm u_{L^2(F)}
		+\frac{L}{P}\norm g_{L^2(I)}\right),
	\end{aligned}
	\]
	where in the last inequality we have used $0<\gamma\le1$ and
	enlarged the constant $C_D$ if necessary.
	This proves \eqref{eq:osc}.
\end{proof}

We now proceed to the proof of \Cref{prop:high}.

\begin{proof}[Proof of Proposition~\ref{prop:high}]
	The dilation $f_L(s)=L^{1/2}f(Ls)$ satisfies
	\[
	(\Hnu f_L)(k)=L^{-1/2}(\Hnu f)(k/L).
	\]
	The set $E/L$ is $(1,\gamma)$-thick, and the full and observed
	$L^2$ norms are preserved. The rescaled radius is $LR$ and the
	rescaled energy half-width is $\kappa=L^2\delta$. We henceforth
	write $R$, $f$, and $E$ for the rescaled quantities and work with
	$L=1$. Put
	\[
	N=\norm f_2^2,\qquad O=\norm{\one_E f}_2^2,\qquad
	a=\nu^2-\tfrac14,\qquad q(r)=R^2-\frac{a}{r^2}.
	\]
	Choose
	\begin{equation}\label{eq:T}
		T=A(1+\kappa)^2\gamma^{-3},
	\end{equation}
	where we will choose the absolute constant $A\ge1$ large enough to absorb the error terms proportional to $N$ into the
	left-hand side. Taking
	$C_0\ge10\sqrt A$ in the high-energy hypothesis, we obtain
	$R\ge10\sqrt T$, and in particular $R^2\ge2\kappa$. Applying
	\eqref{eq:def} and \eqref{eq:con} with half-width $\kappa$, we have
	\[
	-f''-qf=h\quad(r>0),\qquad \norm h_2\le\kappa\norm f_2 .
	\]
	
	We partition the half-line into the unit intervals $I_i=[i,i+1]$,
	$i=0,1,\ldots$, with midpoints $z_i=i+1/2$. Set
	\[
	J_i=(z_i-5,z_i+5)\cap(0,\infty),\qquad
	m_i=\norm f_{L^2(I_i)}^2,\qquad
	o_i=\norm f_{L^2(E\cap I_i)}^2 .
	\]
	Since the intervals $I_i$ have disjoint interiors, we have
	$\sum_i m_i=N$ and $\sum_i o_i=O$. We now divide the proof into four steps.
	
	\par \textbf{Step 1: Partition of the family of unit intervals.}
	For each fixed pair $(\nu,R)$, we partition the indices
	$i=0,1,\ldots$ into four disjoint families
	$\mathcal X_1,\mathcal X_2,\mathcal X_3,\mathcal X_4$.
	The partition may depend on $(\nu,R)$ through the potential $q$.
	The threshold $T$, however, depends only on $\gamma$ and the rescaled
	energy half-width $\kappa$, and the estimates for the four families
	below are uniform in $\nu$ and $R\ge10\sqrt T$.
	
	The first two families together carry only a small fraction of $N$.
	For $\mathcal X_1$ this follows from the mass estimate for a physical
	interval, and for $\mathcal X_2$ from an energy estimate on intervals
	where $q\le-T$. We control the mass on $\mathcal X_3$ by local
	observability on oscillatory intervals and the mass on $\mathcal X_4$
	by quantitative unique continuation on intervals with bounded
	potential. We first use \Cref{lem:trace} to select $\mathcal X_1$
	and then use $T$ to classify the remaining intervals.
	
	\emph{\textbf{1.1: Selection of $\mathcal X_1$ by the physical interval mass estimate.}}
	We first isolate the intervals near the origin, where the term $a/r^2$
	may be singular. Near a turning point, where $q$ vanishes and changes
	sign, we also discard those intervals whose total mass is small by
	\Cref{lem:trace}.
	
	We include in $\mathcal X_1$ every index $i$ with $z_i\le20$.
	Since $z_i$ is the midpoint of the unit interval $I_i$, all these
	intervals lie in $[0,21]$. Applying \Cref{lem:trace} on $[0,21]$,
	we obtain
	\[
	\sum_{z_i\le20}m_i\le\frac{C\kappa}{R}N.
	\]
	
	When $a>0$, the potential $q$ vanishes at the turning point
	$d=\sqrt a/R$. We estimate the total mass of the intervals whose
	midpoints satisfy $|z_i-d|\le20$. Their union is contained in
	\[
	K=[(d-21)_+,d+21],
	\]
	an interval of length at most $42$. Applying \Cref{lem:trace} to $K$,
	we get
	\[
	\sum_{|z_i-d|\le20}m_i
	\le \int_K |f(r)|^2\dd r
	\le \frac{C\kappa}{R}\bigl(42+\sqrt{42(d+21)}\bigr)N
	\le C\kappa\left(\frac1R+\frac{\sqrt d}{R}\right)N.
	\]
	If $d\le R^2/T$, then $\sqrt d/R\le T^{-1/2}$, so the total mass
	of these intervals is at most $C\kappa(R^{-1}+T^{-1/2})N$.
	In this case we also include their indices in $\mathcal X_1$.
	If $a\le0$, or if $a>0$ and $d>R^2/T$, we take
	$\mathcal X_1=\{i:z_i\le20\}$.
	
	Combining the two mass estimates and using $R\ge10\sqrt T$, we obtain
	\begin{equation}\label{eq:X}
		\sum_{i\in\mathcal X_1}m_i
		\le C\kappa\bigl(R^{-1}+T^{-1/2}\bigr)N
		\le C\kappa T^{-1/2}N .
	\end{equation}
	
	\emph{\textbf{1.2: Classification of the remaining intervals by the potential.}}
	Fix $D=e^3$ and $M=400T$. We now assign each $i\notin\mathcal X_1$
	to exactly one of the families $\mathcal X_2,\mathcal X_3,\mathcal X_4$.
	The assignments below ensure that
	\begin{align*}
		i\in\mathcal X_2
		&\quad\Longrightarrow\quad q\le-T \quad\text{on }J_i,\\
		i\in\mathcal X_3
		&\quad\Longrightarrow\quad P_i^2:=\inf_{I_i}q\ge T,\qquad
		\sup_{I_i}q\le DP_i^2,\\
		i\in\mathcal X_4
		&\quad\Longrightarrow\quad |q|\le M \quad\text{on }J_i .
	\end{align*}
	
	For every $i\notin\mathcal X_1$, we have $z_i>20$, so
	$r>z_i-5>15$ throughout $J_i$. Moreover, $q$ is monotone since $q'(r)=2a/r^3$. We distinguish two cases.
	
	\par \textbf{Case 1: $a\le0$.} 
	
	In this case, we have $-\tfrac14\le a\le0$, and hence
	\[
	R^2\le q(r)\le R^2+\frac{1}{4r^2}\le2R^2
	\qquad(r\in J_i).
	\]
	It follows that $P_i^2=\inf_{I_i}q\ge R^2\ge T$ and $\sup_{I_i}q\le2P_i^2\le DP_i^2$. We assign all such indices to $\mathcal X_3$.
	
	\par \textbf{Case 2: $a>0$.} We further distinguish two subcases.
	
	\par \textbf{Subcase 1: $|z_i-d|>20$.} 
	
	For every $r\in J_i$, we have $|r-z_i|<5$, and therefore
	\[
	r>15,\qquad |r-d|\ge |z_i-d|-|r-z_i|>15.
	\]
	Thus $J_i$ lies entirely on one side of $d$. Using $a=R^2d^2$,
	we write
	\[
	q(r)=R^2\frac{(r-d)(r+d)}{r^2}.
	\]
	It follows that $q$ is negative throughout $J_i$ if $z_i<d$,
	and positive throughout $J_i$ if $z_i>d$.
	
	To compare the values of $|q|$ on $J_i$, we take the logarithmic
	derivative of the factorization above:
	\[
	\frac{\mathrm d}{\mathrm dr}\log|q(r)|
	=\frac{1}{r-d}+\frac{1}{r+d}-\frac2r .
	\]
	Since $r+d\ge r$, we obtain
	\[
	\left|\frac{\mathrm d}{\mathrm dr}\log|q(r)|\right|
	\le\frac1{|r-d|}+\frac3r\le\frac4{15}.
	\]
	For any $r,s\in J_i$, we integrate between $r$ and $s$ to obtain
	\[
	\left|\log\frac{|q(r)|}{|q(s)|}\right|
	\le\frac4{15}|r-s|
	\le\frac4{15}|J_i|=\frac83 .
	\]
	Thus $|q(r)|\le e^{8/3}|q(s)|$ for every $r,s\in J_i$.
	Taking the supremum in $r$ and the infimum in $s$, we conclude that
	\[
	\sup_{J_i}|q|\le e^{8/3}\inf_{J_i}|q|
	\le D\inf_{J_i}|q|.
	\]
	
	We can now assign the intervals with $|z_i-d|>20$ by comparing
	$\inf_{J_i}|q|$ with $T$. If $\inf_{J_i}|q|\ge T$ and $q$ is
	negative on $J_i$, then $q\le-T$ throughout $J_i$, and we assign
	$i$ to $\mathcal X_2$. If $\inf_{J_i}|q|\ge T$ and $q$ is positive
	on $J_i$, then, since $I_i\subset J_i$, we have
	\[
	P_i^2=\inf_{I_i}q\ge\inf_{J_i}q\ge T,\qquad
	\sup_{I_i}q\le\sup_{J_i}q\le D\inf_{J_i}q\le DP_i^2 .
	\]
	We assign $i$ to $\mathcal X_3$. Finally, if $\inf_{J_i}|q|<T$,
	then
	\[
	\sup_{J_i}|q|\le D\inf_{J_i}|q|<DT\le M,
	\]
	and we assign $i$ to $\mathcal X_4$.
	
	\par \textbf{Subcase 2: $|z_i-d|\le20$.}  It remains to consider the indices $i\notin\mathcal X_1$ for which
	$a>0$ and $|z_i-d|\le20$. Recall that when $d\le R^2/T$, every
	index satisfying $|z_i-d|\le20$ was included in $\mathcal X_1$.
	Hence $d>R^2/T\ge100$.
	
	Fix $r\in J_i$. Since $|r-z_i|<5$ and $|z_i-d|\le20$, we have
	$|r-d|\le25$. Every $s$ between $d$ and $r$ therefore satisfies
	$s\ge d-25\ge d/2$. Using $a=R^2d^2$, we find that on this segment
	\[
	|q'(s)|=\frac{2R^2d^2}{s^3}
	\le\frac{2R^2d^2}{(d/2)^3}
	=\frac{16R^2}{d}.
	\]
	Since $q(d)=0$, we integrate from $d$ to $r$ to get
	\[
	|q(r)|\le |r-d|\,\frac{16R^2}{d}
	\le400\,\frac{R^2}{d}<400T=M .
	\]
	This holds throughout $J_i$, so we assign $i$ to $\mathcal X_4$.
	This completes the partition of the index set.
	
	\emph{\textbf{Step 2: Small total mass on $\mathcal X_2$.}}
	For $i\in\mathcal X_2$, choose a real-valued cutoff
	$\chi_i\in C_c^\infty(J_i)$ such that $0\le\chi_i\le1$,
	$\chi_i=1$ on $I_i$, and $|\chi_i'|\le C$, with $C$ independent
	of $i$. Multiplying \eqref{eq:def} by $\chi_i^2\overline f$,
	integrating over $J_i$, and taking real parts, we obtain
	\[
	\operatorname{Re}\int_{J_i}h\chi_i^2\overline f\dd r
	=
	\operatorname{Re}\int_{J_i}(-f'')\chi_i^2\overline f\dd r
	-\int_{J_i}q|\chi_i f|^2\dd r .
	\]
	We integrate by parts in the term containing $f''$. Since $\chi_i$
	vanishes near both endpoints of $J_i$, there is no boundary term.
	Using
	$(\chi_i^2\overline f)'=2\chi_i\chi_i'\overline f+
	\chi_i^2\overline{f'}$, we find
	\[
	\begin{aligned}
		\operatorname{Re}\int_{J_i}(-f'')\chi_i^2\overline f\dd r
		&=\operatorname{Re}\int_{J_i}f'(\chi_i^2\overline f)'\dd r\\
		&=\int_{J_i}\chi_i^2|f'|^2\dd r
		+2\operatorname{Re}\int_{J_i}\chi_i\chi_i'f'\overline f\dd r .
	\end{aligned}
	\]
	Expanding the square, we obtain
	\[
	|(\chi_i f)'|^2
	=\chi_i^2|f'|^2
	+2\chi_i\chi_i'\operatorname{Re}(f'\overline f)
	+|\chi_i'|^2|f|^2 .
	\]
	Thus the contribution of $-f''$ is
	$\int_{J_i}|(\chi_i f)'|^2\dd r-\int_{J_i}|\chi_i'|^2|f|^2\dd r$.
	Substituting this identity into the integrated equation and moving
	the cutoff error to the right-hand side, we obtain
	\[
	\int_{J_i}\left(|(\chi_i f)'|^2-q|\chi_i f|^2\right)\dd r
	=
	\operatorname{Re}\int_{J_i}h\chi_i^2\overline f\dd r
	+\int_{J_i}|\chi_i'|^2|f|^2\dd r .
	\]
	
	Since $i\in\mathcal X_2$, we have $-q\ge T$ throughout $J_i$.
	Dropping the nonnegative derivative term on the left and using
	$\chi_i=1$ on $I_i$, we obtain
	\[
	\int_{J_i}\left(|(\chi_i f)'|^2-q|\chi_i f|^2\right)\dd r
	\ge T\int_{J_i}|\chi_i f|^2\dd r
	\ge T\int_{I_i}|f|^2\dd r=Tm_i .
	\]
	On the right, $|\chi_i|\le1$ and $|\chi_i'|\le C$. Hence
	\[
	Tm_i\le\int_{J_i}|h||f|\dd r+C\int_{J_i}|f|^2\dd r .
	\]
	
	The enlarged intervals $J_i$ have uniformly bounded overlap. Indeed,
	if $r\in J_i$, then $z_i\in(r-5,r+5)$. Since consecutive midpoints
	are one unit apart, $\sum_i\one_{J_i}(r)\le11$ for every $r>0$.
	Thus, summing the preceding estimate over $i\in\mathcal X_2$ and
	applying Cauchy--Schwarz on $(0,\infty)$, we obtain
	\[
	T\sum_{i\in\mathcal X_2}m_i
	\le C\left(\int_0^\infty |h||f|\dd r+\norm f_2^2\right)
	\le C\left(\norm h_2\norm f_2+\norm f_2^2\right).
	\]
	Using $\norm h_2\le\kappa\norm f_2$ and dividing by $T$ yields
	\begin{equation}\label{eq:N}
		\sum_{i\in\mathcal X_2}m_i\le C(1+\kappa)T^{-1}N .
	\end{equation}
	Together, \eqref{eq:X} and \eqref{eq:N} show that the masses of
	$\mathcal X_1$ and $\mathcal X_2$ can be absorbed by choosing $A$
	sufficiently large.
	
	\emph{\textbf{Step 3: Local observability on $\mathcal X_3$.}}
	For each $i\in\mathcal X_3$, the potential $q$ is monotone and
	satisfies $P_i^2\le q\le DP_i^2$ on $I_i$, with $P_i^2\ge T\ge1$.
	Since $I_i$ has length one and $E$ is $(1,\gamma)$-thick,
	$|E\cap I_i|\ge\gamma$. Applying \Cref{lem:prufer} to
	$f''+qf=-h$ on $I_i$, with $F=E\cap I_i$ and $P=P_i$, we obtain
	\[
	\sqrt{m_i}\le C_D\gamma^{-3/2}
	\left(\sqrt{o_i}+P_i^{-1}\norm h_{L^2(I_i)}\right).
	\]
	Squaring, using $P_i^{-2}\le T^{-1}$, and summing over $i\in\mathcal X_3$,
	we obtain
	\[
	\sum_{i\in\mathcal X_3}m_i
	\le C\gamma^{-3}\sum_{i\in\mathcal X_3}o_i
	+C\gamma^{-3}T^{-1}
	\sum_{i\in\mathcal X_3}\norm h_{L^2(I_i)}^2 .
	\]
	Here $C$ is absolute since $D=e^3$ is fixed. The intervals $I_i$
	have disjoint interiors, so the two sums on the right are bounded
	by $O$ and $\norm h_2^2\le\kappa^2N$, respectively. Hence
	\begin{equation}\label{eq:P}
		\sum_{i\in\mathcal X_3}m_i
		\le C\gamma^{-3}O+C\gamma^{-3}\kappa^2T^{-1}N .
	\end{equation}
	
	\emph{\textbf{Step 4: Quantitative unique continuation on $\mathcal X_4$.}}
	For every $i\in\mathcal X_4$, we have $z_i>20$ and
	$\sup_{J_i}|q|\le400T$. We apply \Cref{lem:bounded-family} to this
	family with potential bound $M=400T$ and spectral half-width $\kappa$.
	Since $1+\kappa\le T$, we obtain
	\[
	\sum_{i\in\mathcal X_4}m_i
	\le e^{C\sqrt T}O^\theta N^{1-\theta},
	\qquad 0<\theta<1,\qquad \theta^{-1}\le C\log(2/\gamma).
	\]
	
	We now sum the four estimates. By \eqref{eq:X}, \eqref{eq:N},
	and \eqref{eq:P}, the total coefficient of $N$ arising from the
	first three families is at most
	\[
	C\left(\frac{\kappa}{\sqrt T}
	+\frac{1+\kappa}{T}
	+\frac{\gamma^{-3}\kappa^2}{T}\right)
	\le C\bigl(A^{-1/2}+A^{-1}\bigr),
	\]
	where the last inequality follows from \eqref{eq:T}. Fix $A$
	sufficiently large that this coefficient is at most $1/2$. Thus
	\begin{equation}\label{eq:remove}
		\sum_{i\in\mathcal X_1\cup\mathcal X_2\cup\mathcal X_3}m_i
		\le\tfrac12N+C\gamma^{-3}O .
	\end{equation}
	Adding the estimate on $\mathcal X_4$ and using
	$\sum_i m_i=N$, we conclude that
	\[
	N\le\tfrac12N+C\gamma^{-3}O
	+e^{C\sqrt T}O^\theta N^{1-\theta}.
	\]
	
	We may assume $N>0$. Since $0\le O\le N$, we have
	$O\le O^\theta N^{1-\theta}$. Also,
	$\gamma^{-3}\le T\le e^{C\sqrt T}$. Absorbing $N/2$ into the
	left-hand side and dividing by $N^{1-\theta}$, we get
	\[
	N^\theta\le e^{C\sqrt T}O^\theta .
	\]
	Taking the $1/(2\theta)$ power and using \eqref{eq:T}, we obtain
	\[
	\norm f_2
	\le \exp\!\left(\frac{C\sqrt T}{\theta}\right)\norm{\one_E f}_2
	\le \exp\!\left(
	C(1+\kappa)\gamma^{-3/2}\log(2/\gamma)
	\right)\norm{\one_E f}_2 .
	\]
	Returning to the original scale, we recover $\kappa=L^2\delta$ and the
	high-energy condition
	$LR\ge C_0(1+L^2\delta)\gamma^{-3/2}$. Since the dilation preserves
	both norms, this proves \Cref{prop:high}.
\end{proof}
\section{Resolvent estimates and Schr\"odinger observability}\label{sec:applications}
We first prove the half-line observability estimate in
\cref{thm:halfline}. Since the spectral and observability estimates
are uniform in the Bessel order, we can apply them to each spherical
harmonic component and sum to obtain \cref{thm:full}. We then prove
that thickness is necessary for radial observation and deduce exact
controllability from the full-space observability estimate.

\subsection{Proof of Theorem~\ref{thm:halfline}}

We first derive a resolvent estimate for $L_\nu$ from
\cref{thm:bands}. We keep track of the constants in this
step, since they determine both the observation time and the
observation constant in \cref{thm:halfline}.

\begin{proposition}\label{prop:resolvent}
	Let $E$ satisfy \eqref{eq:thick}, fix $\delta>0$, and let
	$K=K(\gamma,L^2\delta)$ be the constant in
	\eqref{intro:energy-estimate}. For every $\nu\ge-1/2$,
	$\lambda\in\R$, and $f\in D(L_\nu)$, we have
	\begin{equation}\label{eq:resolvent}
		\norm f_2^2
		\le \frac{2K+1}{\delta^2}\norm{(L_\nu-\lambda)f}_2^2
		+2K\norm{\one_E f}_2^2 .
	\end{equation}
\end{proposition}

\begin{proof}
	 The proof presented here is inspired by Green’s argument \cite{Green}.
	First suppose that $\lambda\ge0$ and write $I=I_{\lambda,\delta}$.
	Decompose $f=f_0+f_1$, where
	\[
	f_0=\Hnu(\one_I\Hnu f),
	\qquad
	f_1=\Hnu(\one_{\Rp\setminus I}\Hnu f).
	\]
	Since $\Hnu$ is unitary, this decomposition is orthogonal in
	$L^2(\Rp)$. The Hankel transform of $f_0$ is supported in $I$, so by
	\eqref{intro:energy-estimate}, we have 
	\begin{align*}
		\norm f_2^2= \norm{f_0}_2^2+\norm{f_1}_2^2 \le K\norm{\one_E(f-f_1)}_2^2+\norm{f_1}_2^2 \le 2K\norm{\one_E f}_2^2+(2K+1)\norm{f_1}_2^2 .
	\end{align*}
	To estimate the last term, observe that $|k^2-\lambda|>\delta$
	for $k\in\Rp\setminus I$. Hence, by \eqref{intro:operator}, we get
	\[
	\delta^2\norm{f_1}_2^2
	\le \int_{\Rp\setminus I}
	|k^2-\lambda|^2 |(\Hnu f)(k)|^2\dd k
	\le \norm{(L_\nu-\lambda)f}_2^2 .
	\]
Combining these inequalities, we obtain \eqref{eq:resolvent}
for $\lambda\ge0$.
	
	If $\lambda<0$, then $k^2\le |k^2-\lambda|$ for all $k\ge0$.
	It follows from \eqref{intro:operator} that
	$\norm{L_\nu f}_2\le\norm{(L_\nu-\lambda)f}_2$.
	Applying \eqref{eq:resolvent} at $\lambda=0$ therefore yields the
	claim for every $\lambda<0$ as well.
\end{proof}

We now pass from \eqref{eq:resolvent} to observability in time.
For this step we use the following implication of Miller's resolvent
criterion, stated here for a bounded observation operator.

\begin{proposition}[Miller {\cite[Theorem~2.4]{Miller}}]\label{lem:time}
	Let $\mathsf H$ and $\mathsf Y$ be Hilbert spaces, let $A$ be
	self-adjoint on $\mathsf H$, and let $B:\mathsf H\to\mathsf Y$ be
	bounded. Suppose that there exist $M,m>0$ such that
	\begin{equation}\label{eq:abstract-resolvent}
		\norm v_{\mathsf H}^2
		\le M\norm{(A-\lambda)v}_{\mathsf H}^2
		+m\norm{Bv}_{\mathsf Y}^2
		\qquad (\lambda\in\R,\ v\in D(A)).
	\end{equation}
	Then, for every $T>\pi\sqrt M$ and every $v\in\mathsf H$,
	\begin{equation}\label{eq:abstract-time}
		\norm v_{\mathsf H}^2
		\le \frac{2mT}{T^2-\pi^2M}
		\int_0^T \norm{Be^{-\ii tA}v}_{\mathsf Y}^2\dd t .
	\end{equation}
\end{proposition}
We are now in a position to prove \cref{thm:halfline}.
\begin{proof}[Proof of \cref{thm:halfline}]
	We apply Proposition~\ref{lem:time} with $A=L_\nu$ on $L^2(\Rp)$
	and $Bf=\one_E f$. By \eqref{intro:operator}, $L_\nu$ is
	self-adjoint. The observation operator $B$ is bounded since
	$\norm{\one_E f}_2\le \norm f_2$.
	
	To verify the resolvent hypothesis \eqref{eq:abstract-resolvent},
	take $\delta=L^{-2}$ in Proposition~\ref{prop:resolvent}.
	Then $L^2\delta=1$, so the constant in \eqref{eq:resolvent} is
	$K=K(\gamma,1)=K_\gamma$. Comparing \eqref{eq:resolvent} with
	\eqref{eq:abstract-resolvent}, we obtain
	\[
	M=\frac{2K+1}{\delta^2}=(2K_\gamma+1)L^4,
	\qquad
	m=2K_\gamma .
	\]
	
	By \eqref{intro:constants}, $\pi\sqrt M=T_*$. Hence, for every
	$T>T_*$, by Proposition~\ref{lem:time}, we know that
	\[
	\norm f_2^2
	\le \frac{2mT}{T^2-\pi^2M}
	\int_0^T \norm{\one_E e^{-\ii tL_\nu}f}_2^2\dd t
	\qquad \bigl(f\in L^2(\Rp)\bigr).
	\]
	Substituting $m=2K_\gamma$ and $\pi^2M=T_*^2$ into the prefactor,
	we get $4K_\gamma T/(T^2-T_*^2)=C_T$, which proves
	\eqref{intro:half-line-observation}.
\end{proof}
\subsection{Proof of Theorem~\ref{thm:full}}

In this subsection, we prove \cref{thm:full} by making use of
\cref{thm:bands,thm:halfline} and the spherical harmonic expansion.
Since both the potential $\beta|x|^{-2}$ and the observation
region $\Omega_E$ are radial, we may consider the restriction
of $P_\beta$ to each spherical harmonic component separately.
Here the uniformity of the estimates in
\cref{thm:bands,thm:halfline} with respect to the order $\nu$
will play an essential role.

We first recall some basic facts about spherical harmonics.
For each $\ell\in\mathbb N_0$, let
$\{Y_{\ell,m}\}_{m=1}^{d_{n,\ell}}$ be an orthonormal basis
of the space of spherical harmonics of degree $\ell$ on
$\mathbb S^{n-1}$. Recall that
\[
 -\Delta_{\mathbb S^{n-1}}Y_{\ell,m}
 =\ell(\ell+n-2)Y_{\ell,m},
\]
and that the collection of all such spherical harmonics forms
an orthonormal basis of $L^2(\mathbb S^{n-1})$.
Thus, for any $u\in L^2(\R^n)$, we have
\begin{equation}\label{eq:spherical-expansion}
 u(r\theta)=\sum_{\ell=0}^\infty\sum_{m=1}^{d_{n,\ell}}
 a_{\ell,m}(r)Y_{\ell,m}(\theta),
 \qquad
 v_{\ell,m}(r)=r^{(n-1)/2}a_{\ell,m}(r),
\end{equation}
where
\[
 a_{\ell,m}(r)=\int_{\mathbb S^{n-1}}
 u(r\theta)\overline{Y_{\ell,m}(\theta)}\dd\theta.
\]
By Parseval's identity and the change to polar coordinates,
we obtain
\begin{equation}\label{eq:parseval-sphere}
 \begin{aligned}
 \norm u_{L^2(\R^n)}^2
 &=\sum_{\ell,m}\norm{v_{\ell,m}}_{L^2(\Rp)}^2,\\
 \norm{\one_{\Omega_E}u}_{L^2(\R^n)}^2
 &=\sum_{\ell,m}\norm{\one_Ev_{\ell,m}}_{L^2(\Rp)}^2.
 \end{aligned}
\end{equation}
In particular, the mapping
\[
 \mathcal U:L^2(\R^n)\longrightarrow
 \bigoplus_{\ell=0}^\infty
 \bigoplus_{m=1}^{d_{n,\ell}}L^2(\Rp),
 \qquad
 u\longmapsto (v_{\ell,m})_{\ell,m},
\]
is unitary.

We next consider the action of $P_\beta$ on each spherical
harmonic component. Recalling that
\[
 -\Delta=-\partial_r^2-\frac{n-1}{r}\partial_r
 -\frac{1}{r^2}\Delta_{\mathbb S^{n-1}},
\]
we see that the radial operator corresponding to spherical
harmonics of degree $\ell$ is given by
\[
 -\partial_r^2-\frac{n-1}{r}\partial_r
 +\frac{\ell(\ell+n-2)+\beta}{r^2}.
\]
A simple calculation gives
\begin{equation}\label{eq:radial-conjugation}
 \begin{aligned}
 &r^{(n-1)/2}
 \left(-\partial_r^2-\frac{n-1}{r}\partial_r
 +\frac{\ell(\ell+n-2)+\beta}{r^2}\right)
 r^{-(n-1)/2}\\
 &\quad=-\partial_r^2+
 \frac{\ell(\ell+n-2)+\beta+(n-1)(n-3)/4}{r^2}\\
 &\quad=-\partial_r^2+\frac{\nu_\ell^2-1/4}{r^2},
 \end{aligned}
\end{equation}
where
\begin{equation}\label{eq:angular-order}
 \nu_\ell=\sqrt{\left(\ell+\frac{n-2}{2}\right)^2+\beta}.
\end{equation}
Clearly, $\nu_\ell\ge0$ for all $\ell\ge0$, since
$\beta\ge-(n-2)^2/4$.

To justify the above calculation for the Friedrichs
realization of $P_\beta$, we consider the corresponding
quadratic forms. For $\nu\ge0$, denote by $q_\nu$ the closure
of the quadratic form
\[
 q_\nu[v]=\int_0^\infty
 \left(|v'(r)|^2+\frac{\nu^2-1/4}{r^2}|v(r)|^2\right)\dd r,
 \qquad v\in C_c^\infty(\Rp),
\]
which is nonnegative by Hardy's inequality.
Recall that the self-adjoint operator associated with $q_\nu$
is precisely $L_\nu$ defined in \eqref{intro:operator}.

Suppose first that the sum in \eqref{eq:spherical-expansion}
is finite and that $a_{\ell,m}\in C_c^\infty(\Rp)$.
It follows from \eqref{eq:radial-conjugation} and the
orthogonality of spherical harmonics that
\begin{equation}\label{eq:form-sum}
 q_\beta[u]=\sum_{\ell,m}q_{\nu_\ell}[v_{\ell,m}].
\end{equation}
We claim that the above identity holds for all
$u\in D(q_\beta)$. Indeed, given
$u\in C_c^\infty(\R^n\setminus\{0\})$, we can find
$0<a<b<\infty$ such that
\[
 \supp u\subset\{x\in\R^n:a<|x|<b\}.
\]
Let
\[
 u_N(r\theta)=\sum_{\ell=0}^N\sum_{m=1}^{d_{n,\ell}}
 a_{\ell,m}(r)Y_{\ell,m}(\theta).
\]
Then $u_N\to u$ in $H^1(\R^n)$ as $N\to\infty$.
Since all the $u_N$ are supported in the same annulus
and $|x|^{-2}$ is bounded there, we also have
\[
 q_\beta[u-u_N]+\norm{u-u_N}_{L^2(\R^n)}^2
 \longrightarrow0.
\]
Consequently, finite spherical harmonic sums with coefficients
in $C_c^\infty(\Rp)$ form a core for $q_\beta$.
On the other hand, finite sequences with entries in
$C_c^\infty(\Rp)$ form a core for
$\bigoplus_{\ell,m}q_{\nu_\ell}$. This follows by first
truncating the sequence and then using the density of
$C_c^\infty(\Rp)$ in each $D(q_{\nu_\ell})$ with respect
to the corresponding form norm.

By taking closures in \eqref{eq:form-sum}, we thus obtain
the desired identity of quadratic forms. It follows from
the representation theorem for closed quadratic forms and
the spectral theorem that
\begin{equation}\label{eq:direct-sum}
 \mathcal U P_\beta\mathcal U^{-1}
 =\bigoplus_{\ell,m}L_{\nu_\ell},
 \qquad
 \mathcal U e^{-\ii tP_\beta}\mathcal U^{-1}
 =\bigoplus_{\ell,m}e^{-\ii tL_{\nu_\ell}}.
\end{equation}
Here the domain of $\bigoplus_{\ell,m}L_{\nu_\ell}$
consists of all $(v_{\ell,m})\in
\bigoplus_{\ell,m}L^2(\Rp)$ satisfying
\[
 v_{\ell,m}\in D(L_{\nu_\ell})\quad\text{for all } \ell,m,
 \qquad
 \sum_{\ell,m}\norm{L_{\nu_\ell}v_{\ell,m}}_2^2<\infty.
\]
Notice that the above argument also applies to the critical
case $\beta=-(n-2)^2/4$. In this case $\nu_0=0$ and the
quadratic form corresponding to the zeroth spherical harmonic
is given by \eqref{eq:critical-form}.

We are now in a position to prove \cref{thm:full}.

\begin{proof}[Proof of \cref{thm:full}]
Let $S=[\lambda-\delta,\lambda+\delta]$ and
$u\in L^2(\R^n)$ satisfy $u=\one_S(P_\beta)u$.
By \eqref{eq:direct-sum} and the functional calculus, we have
\[
 \mathcal U\one_S(P_\beta)\mathcal U^{-1}
 =\bigoplus_{\ell,m}\one_S(L_{\nu_\ell}).
\]
Hence, writing $\mathcal Uu=(v_{\ell,m})_{\ell,m}$, we obtain
\[
 v_{\ell,m}=\one_S(L_{\nu_\ell})v_{\ell,m}
 \qquad\text{for all }\ell,m.
\]
In view of \eqref{intro:operator}, this amounts to saying that
\[
 \supp\mathcal H_{\nu_\ell}v_{\ell,m}
 \subset\{k\ge0:k^2\in S\}=I_{\lambda,\delta}.
\]
Applying \cref{thm:bands} with $\nu=\nu_\ell$, we get
\[
 \norm{v_{\ell,m}}_{L^2(\Rp)}^2
 \le K(\gamma,L^2\delta)
 \norm{\one_Ev_{\ell,m}}_{L^2(\Rp)}^2.
\]
Since $K(\gamma,L^2\delta)$ is independent of $\ell$,
summing the above inequalities over $\ell$ and $m$ and
using \eqref{eq:parseval-sphere}, we obtain
\[
 \begin{aligned}
 \norm u_{L^2(\R^n)}^2=\sum_{\ell,m}\norm{v_{\ell,m}}_{L^2(\Rp)}^2\le K(\gamma,L^2\delta)
 \sum_{\ell,m}\norm{\one_Ev_{\ell,m}}_{L^2(\Rp)}^2=K(\gamma,L^2\delta)\norm u_{L^2(\Omega_E)}^2.
 \end{aligned}
\]
This proves \eqref{intro:full-space-window}.

In particular, when $\beta=0$, we have $P_0=-\Delta$.
For completeness, we recall that
$C_c^\infty(\R^n\setminus\{0\})$ is dense in $H^1(\R^n)$
for $n\ge2$. Indeed, for $n\ge3$, choose a smooth radial
cutoff function $\chi_\varepsilon$ such that
\[
 0\le\chi_\varepsilon\le1,\qquad
 \chi_\varepsilon(x)=
 \begin{cases}
 0,& |x|\le\varepsilon,\\
 1,& |x|\ge2\varepsilon,
 \end{cases}
 \qquad
 |\nabla\chi_\varepsilon|\le C\varepsilon^{-1}.
\]
Then
\[
 \norm{\nabla\chi_\varepsilon}_{L^2(\R^n)}^2
 \le C\varepsilon^{n-2}\longrightarrow0
 \qquad\text{as }\varepsilon\to0.
\]
For $n=2$, we take instead
\[
 \chi_\varepsilon(x)=
 \chi\left(\frac{\log(|x|/\varepsilon^2)}
 {|\log\varepsilon|}\right),
 \qquad 0<\varepsilon<1,
\]
where $\chi\in C^\infty(\R)$ satisfies $0\le\chi\le1$,
$\chi(s)=0$ for $s\le0$ and $\chi(s)=1$ for $s\ge1$.
In this case,
\[
 \norm{\nabla\chi_\varepsilon}_{L^2(\R^2)}^2
 \le\frac{C}{|\log\varepsilon|^2}
 \int_{\varepsilon^2}^{\varepsilon}\frac{\dd r}{r}
 =\frac{C}{|\log\varepsilon|}\longrightarrow0.
\]
In either case, for any $\varphi\in C_c^\infty(\R^n)$,
we have
\[
 \chi_\varepsilon\varphi\longrightarrow\varphi
 \quad\text{in }H^1(\R^n),
\]
which proves the density assertion. Thus $P_0$ coincides
with the usual nonnegative Laplacian on $\R^n$, and
\[
 \widehat{\one_S(P_0)u}(\xi)
 =\one_S(|\xi|^2)\widehat u(\xi).
\]
This completes the proof of the first assertion.

It remains to prove \eqref{intro:full-space-observation}.
Let $u_0\in L^2(\R^n)$ and write
$\mathcal Uu_0=(v_{\ell,m})_{\ell,m}$. By
\eqref{eq:direct-sum}, we have
\[
 \mathcal U(e^{-\ii tP_\beta}u_0)
 =\big(e^{-\ii tL_{\nu_\ell}}v_{\ell,m}\big)_{\ell,m}.
\]
On the other hand, it follows from \cref{thm:halfline}
that for any $T>T_*$,
\[
 \norm{v_{\ell,m}}_{L^2(\Rp)}^2
 \le C_T\int_0^T
 \norm{\one_Ee^{-\ii tL_{\nu_\ell}}v_{\ell,m}}_{L^2(\Rp)}^2
 \dd t,
\]
where both $T_*$ and $C_T$ are independent of $\ell$.
Consequently, by \eqref{eq:parseval-sphere} and Tonelli's
theorem,
\begin{align*}
 \norm{u_0}_{L^2(\R^n)}^2
 &=\sum_{\ell,m}\norm{v_{\ell,m}}_{L^2(\Rp)}^2\\
 &\le C_T\sum_{\ell,m}\int_0^T
 \norm{\one_Ee^{-\ii tL_{\nu_\ell}}v_{\ell,m}}_{L^2(\Rp)}^2
 \dd t\\
 &=C_T\int_0^T\sum_{\ell,m}
 \norm{\one_Ee^{-\ii tL_{\nu_\ell}}v_{\ell,m}}_{L^2(\Rp)}^2
 \dd t\\
 &=C_T\int_0^T\int_{\Omega_E}
 |e^{-\ii tP_\beta}u_0(x)|^2\dd x\dd t.
\end{align*}
Finally, since the constants in
\cref{thm:bands,thm:halfline} are uniform in $\nu$,
the above estimates are independent of both $n$ and $\beta$
in the stated range.
This completes the proof.
\end{proof}
\subsection{Exact controllability}

As an application of \cref{thm:full}, we establish the exact
controllability of the Schr\"odinger equation with an
inverse-square potential. To this end, let
\[
 B:L^2(\Omega_E)\longrightarrow L^2(\R^n)
\]
be the extension operator defined by
\[
 Bh(x)=
 \begin{cases}
 h(x),&x\in\Omega_E,\\
 0,&x\notin\Omega_E.
 \end{cases}
\]
Clearly, its adjoint $B^*$ is the restriction operator
from $L^2(\R^n)$ to $L^2(\Omega_E)$.

Consider the following controlled Schr\"odinger equation
\begin{equation}\label{eq:controlled}
 \begin{cases}
 \ii\partial_tu=P_\beta u+Bh,
     &(t,x)\in(0,T)\times\R^n,\\
 u(0,x)=u_0(x),&x\in\R^n.
 \end{cases}
\end{equation}
By the Hilbert uniqueness method of Lions~\cite{Lions1988},
we have the following consequence of \cref{thm:full}.

\begin{corollary}\label{cor:control}
 Under the hypotheses of \cref{thm:full}, let $T>T_*$.
 Then, for any $u_0,u_1\in L^2(\R^n)$, there exists a control
 $h\in L^2((0,T)\times\Omega_E)$ such that the mild solution
 of \eqref{eq:controlled} satisfies $u(T)=u_1$. Moreover,
 \begin{equation}\label{eq:control-cost}
 \norm{h}_{L^2((0,T)\times\Omega_E)}
 \le\sqrt{C_T}\,
 \norm{u_1-e^{-\ii TP_\beta}u_0}_{L^2(\R^n)},
 \end{equation}
 where $T_*$ and $C_T$ are given by \eqref{intro:constants}.
\end{corollary}

\begin{proof}
 For the convenience of the reader, we include the proof.
 By Duhamel's formula, the solution of \eqref{eq:controlled}
 at time $T$ is given by
 \[
 u(T)=e^{-\ii TP_\beta}u_0
 -\ii\int_0^T e^{-\ii(T-s)P_\beta}Bh(s)\dd s.
 \]
 Define the bounded linear operator
 \[
 W:L^2((0,T)\times\Omega_E)\longrightarrow L^2(\R^n)
 \]
 by
 \[
 Wh=-\ii\int_0^T e^{-\ii(T-s)P_\beta}Bh(s)\dd s.
 \]
 It suffices to find $h\in L^2((0,T)\times\Omega_E)$
 satisfying
 \[
 Wh=u_1-e^{-\ii TP_\beta}u_0.
 \]

 Since $P_\beta$ is self-adjoint, a direct calculation gives
 \[
 (W^*z)(s)=\ii B^*e^{\ii(T-s)P_\beta}z,
 \qquad z\in L^2(\R^n).
 \]
 Applying \eqref{intro:full-space-observation} with initial
 datum $e^{\ii TP_\beta}z$, we obtain
 \begin{align*}
 \norm{W^*z}_{L^2((0,T)\times\Omega_E)}^2
 &=\int_0^T
 \norm{B^*e^{\ii(T-s)P_\beta}z}_{L^2(\Omega_E)}^2\dd s\\
 &=\int_0^T
 \norm{B^*e^{-\ii sP_\beta}(e^{\ii TP_\beta}z)}
 _{L^2(\Omega_E)}^2\dd s\\
 &\ge C_T^{-1}
 \norm{e^{\ii TP_\beta}z}_{L^2(\R^n)}^2\\
 &=C_T^{-1}\norm z_{L^2(\R^n)}^2.
 \end{align*}
 Consequently, the bounded self-adjoint operator
 $\mathcal G=WW^*$ satisfies
 \[
 \ip{\mathcal Gz}{z}
 =\norm{W^*z}_{L^2((0,T)\times\Omega_E)}^2
 \ge C_T^{-1}\norm z_{L^2(\R^n)}^2.
 \]
 Hence $\mathcal G$ is invertible on $L^2(\R^n)$ and
 $\norm{\mathcal G^{-1}}\le C_T$.

 Now put
 \[
 z=u_1-e^{-\ii TP_\beta}u_0
 \quad\text{and}\quad
 h=W^*\mathcal G^{-1}z.
 \]
 Then $Wh=WW^*\mathcal G^{-1}z=z$, which implies that
 $u(T)=u_1$. Moreover,
 \[
 \begin{aligned}
 \norm h_{L^2((0,T)\times\Omega_E)}^2
 =\ip{WW^*\mathcal G^{-1}z}{\mathcal G^{-1}z}=\ip{z}{\mathcal G^{-1}z}\le C_T\norm z_{L^2(\R^n)}^2.
 \end{aligned}
 \]
 This proves \eqref{eq:control-cost}.
\end{proof}

\section{Radial thick sets and the 1-GCC}
\label{sec:geometry}

We have seen in \cref{thm:full} that the thickness of $E$
is sufficient for $\Omega_E$ to be an observable set for
$P_\beta$. A natural question is whether this condition is
also necessary. In this section, we give an affirmative
answer to this question and thereby complete the proof of
\cref{cor:characterization}. We also construct a class of
radial observable sets which fail to satisfy the $1$-GCC
and discuss the relevance of the width of the Fourier
shells in Wang's question.

\subsection{Characterization of radial observable sets}
\label{sec:necessity}

We first establish the equivalence between the thickness
of $E$ in $\Rp$ and that of $\Omega_E$ in $\R^n$.
In what follows, we shall use the equivalent formulation
of thickness in terms of balls instead of cubes.

\begin{proposition}\label{prop:geometry}
 Let $n\ge2$ and let $E\subset\Rp$ be measurable.
 Then $\Omega_E$ is thick in $\R^n$ if and only if
 $E$ is thick in the sense of \cref{def:thick}.
\end{proposition}

\begin{proof}
 Suppose first that $E$ is $(L,\gamma)$-thick.
 Given $x\in\R^n$, let $v=x/|x|$ if $x\ne0$ and take
 any unit vector $v$ otherwise. Observe that
 \[
 \{x+tv+y:L\le t\le3L,\ y\in v^\perp,\ |y|\le L/2\}
 \subset B(x,4L).
 \]
 For each $y\in v^\perp$ with $|y|\le L/2$, put
 \[
 \rho_y(t)=|x+tv+y|
 =\sqrt{(|x|+t)^2+|y|^2}.
 \]
 It is easy to see that
 \[
 \frac{2}{\sqrt5}\le
 \rho_y'(t)=\frac{|x|+t}{\sqrt{(|x|+t)^2+|y|^2}}
 \le1,\qquad L\le t\le3L.
 \]
 In particular,
 \[
 \rho_y(3L)-\rho_y(L)\ge\frac{4L}{\sqrt5}>L.
 \]
 Hence, by a change of variables and the thickness of $E$,
 we have
 \[
 \begin{aligned}
 \int_L^{3L}\one_E(\rho_y(t))\dd t
 &\ge\int_{\rho_y(L)}^{\rho_y(3L)}\one_E(r)\dd r\\
 &\ge\gamma L.
 \end{aligned}
 \]
 Integrating the above inequality with respect to $y$,
 we obtain
 \[
 \begin{aligned}
 |\Omega_E\cap B(x,4L)|
 &\ge\int_{\substack{y\in v^\perp\\ |y|\le L/2}}
 \int_L^{3L}\one_E(\rho_y(t))\dd t\dd y\\
 &\ge\gamma L\,\omega_{n-1}(L/2)^{n-1},
 \end{aligned}
 \]
 where $\omega_m$ denotes the volume of the unit ball
 in $\R^m$. Since $x\in\R^n$ is arbitrary, this proves
 the thickness of $\Omega_E$.

 Conversely, suppose that $\Omega_E$ is thick in $\R^n$.
 Then there exist $s,\eta>0$ such that
 \[
 |\Omega_E\cap B(x,s)|\ge\eta\omega_ns^n
 \qquad\text{for all }x\in\R^n.
 \]
 Given $a\ge0$, take $x=(a+2s)e_1$, where
 $e_1=(1,0,\ldots,0)$. Clearly,
 \[
 B(x,s)\subset\{z\in\R^n:a+s<|z|<a+3s\}.
 \]
 For $y\in e_1^{\perp}$ with $|y|<s$, let
 \[
 I_y=\big(-\sqrt{s^2-|y|^2},\sqrt{s^2-|y|^2}\big)
 \]
 and
 \[
 \rho_y(t)=\sqrt{(a+2s+t)^2+|y|^2},
 \qquad t\in I_y.
 \]
 Since $a+2s+t\ge s$ and $|y|\le s$, we have
 \[
 \rho_y'(t)
 =\frac{a+2s+t}{\sqrt{(a+2s+t)^2+|y|^2}}
 \ge\frac1{\sqrt2}.
 \]
 It follows that
 \[
 \int_{I_y}\one_E(\rho_y(t))\dd t
 \le\sqrt2\int_a^{a+3s}\one_E(r)\dd r.
 \]
 Consequently,
 \[
 \begin{aligned}
 \eta\omega_ns^n
 &\le|\Omega_E\cap B(x,s)|\\
 &=\int_{\substack{y\in e_1^\perp\\ |y|<s}}
 \int_{I_y}\one_E(\rho_y(t))\dd t\dd y\\
 &\le\sqrt2\,\omega_{n-1}s^{n-1}
 |E\cap[a,a+3s]|.
 \end{aligned}
 \]
 Thus
 \[
 |E\cap[a,a+3s]|
 \ge\frac{\eta\omega_n}{3\sqrt2\,\omega_{n-1}}(3s)
 \qquad\text{for all }a\ge0,
 \]
 which proves the desired assertion.
\end{proof}

\begin{remark}
 As can be seen from the proof of \cref{prop:geometry},
 the relation between the thickness parameters of $E$
 and those of $\Omega_E$ may depend on the dimension $n$.
 The constants in \cref{thm:full} are uniform in $n$
 for fixed thickness parameters of $E$.
\end{remark}

We are now ready to prove \cref{cor:characterization}.
The main point is to show the necessity of thickness
for the observability of the half-line operator $L_\nu$.
For this purpose, we shall construct a sequence of functions
supported far away from the origin, where the contribution
of the inverse-square potential becomes arbitrarily small.

\begin{proof}[Proof of \cref{cor:characterization}]
 By \cref{prop:geometry}, the first two assertions are
 equivalent. Moreover, it follows from \cref{thm:full}
 that the first assertion implies both the third and the
 fourth assertions. The corresponding implications on the
 half-line follow from \cref{thm:bands,thm:halfline}.

 We first prove the converse implications on the half-line.
 Fix $\nu\ge-1/2$ and suppose that $E$ is not thick.
 By \cref{def:thick}, for each $j\in\mathbb N$, there
 exists $x_j\ge0$ such that
 \[
 |E\cap[x_j,x_j+3j]|<\frac1j.
 \]
 Take $\psi\in C_c^\infty(1,2)$ with $\norm\psi_2=1$
 and define
 \[
 w_j(r)=j^{-1/2}\psi\left(\frac{r-x_j}{j}\right).
 \]
 Then $\norm{w_j}_2=1$ and
 \[
 \supp w_j\subset[x_j+j,x_j+2j].
 \]
 In particular,
 \begin{equation}\label{eq:necessity-small-mass}
 \begin{aligned}
 \norm{\one_Ew_j}_2^2
 &\le\frac1j\norm\psi_\infty^2
 |E\cap[x_j,x_j+3j]|\\
 &\le\frac1{j^2}\norm\psi_\infty^2.
 \end{aligned}
 \end{equation}
 On the other hand, since $w_j\in C_c^\infty(\Rp)
 \subset D(L_\nu)$ and $r\ge j$ on its support, we have
 \begin{equation}\label{eq:necessity-small-energy}
 \begin{aligned}
 \norm{L_\nu w_j}_2
 &\le\norm{w_j''}_2+
 \left|\nu^2-\frac14\right|\norm{r^{-2}w_j}_2\\
 &\le\frac1{j^2}
 \left(\norm{\psi''}_2+\left|\nu^2-\frac14\right|\right).
 \end{aligned}
 \end{equation}

 We claim that the spectral inequality on $[0,\delta]$
 fails for every $\delta>0$. Indeed, let
 $\Pi_0=\one_{[0,\delta]}(L_\nu)$. Since $L_\nu$ is
 nonnegative, it follows from the spectral theorem and
 \eqref{eq:necessity-small-energy} that
 \[
 \norm{(I-\Pi_0)w_j}_2
 \le\frac1\delta\norm{L_\nu w_j}_2
 \longrightarrow0
 \qquad\text{as }j\to\infty.
 \]
 Hence $\norm{\Pi_0w_j}_2\to1$. However, by
 \eqref{eq:necessity-small-mass},
 \[
 \begin{aligned}
 \norm{\one_E\Pi_0w_j}_2
 &\le\norm{\one_Ew_j}_2+\norm{(I-\Pi_0)w_j}_2\\
 &\longrightarrow0
 \qquad\text{as }j\to\infty.
 \end{aligned}
 \]
 This proves the claim.

 To show that $E$ cannot be an observable set for $L_\nu$,
 let $T>0$ be arbitrary. Since
 \[
 e^{-\ii tL_\nu}w_j-w_j
 =-\ii\int_0^t e^{-\ii sL_\nu}L_\nu w_j\dd s,
 \]
 the unitarity of $e^{-\ii sL_\nu}$ yields
 \[
 \norm{e^{-\ii tL_\nu}w_j-w_j}_2
 \le t\norm{L_\nu w_j}_2,
 \qquad 0\le t\le T.
 \]
 Therefore, by \eqref{eq:necessity-small-mass} and
 \eqref{eq:necessity-small-energy},
 \[
 \begin{aligned}
 \int_0^T\norm{\one_Ee^{-\ii tL_\nu}w_j}_2^2\dd t
 &\le\int_0^T
 \big(\norm{\one_Ew_j}_2+t\norm{L_\nu w_j}_2\big)^2\dd t\\
 &\le T\big(\norm{\one_Ew_j}_2
 +T\norm{L_\nu w_j}_2\big)^2\\
 &\longrightarrow0
 \qquad\text{as }j\to\infty.
 \end{aligned}
 \]
 Recalling that $\norm{w_j}_2=1$, we conclude that the
 observability inequality fails for every $T>0$.

 Finally, we consider the necessity of thickness in
 $\R^n$. Let $Y_{0,1}$ be the normalized constant spherical
 harmonic on $\mathbb S^{n-1}$ and take
 \[
 u(r\theta)=r^{-(n-1)/2}v(r)Y_{0,1}(\theta),
 \qquad v\in L^2(\Rp).
 \]
 By \eqref{eq:parseval-sphere} and \eqref{eq:direct-sum},
 we have
 \[
 \norm u_{L^2(\R^n)}=\norm v_{L^2(\Rp)}
 \]
 and
 \[
 \norm{\one_{\Omega_E}e^{-\ii tP_\beta}u}_{L^2(\R^n)}
 =\norm{\one_Ee^{-\ii tL_{\nu_0}}v}_{L^2(\Rp)},
 \]
 where
 \[
 \nu_0=\sqrt{\frac{(n-2)^2}{4}+\beta}.
 \]
 Similarly, for any $\delta>0$,
 \[
 \one_{[0,\delta]}(P_\beta)u(r\theta)
 =r^{-(n-1)/2}
 \big(\one_{[0,\delta]}(L_{\nu_0})v\big)(r)
 Y_{0,1}(\theta).
 \]
 Thus, either the third or the fourth assertion implies
 the corresponding estimate on the half-line for
 $L_{\nu_0}$. By what we have proved above, $E$ must
 be thick. This completes the proof.
\end{proof}

\subsection{Observable sets failing the 1-GCC}

Following \cite{GJM}, we say that a measurable set
$\Omega\subset\R^n$ satisfies the $1$-GCC if there exist
$S,\eta>0$ such that
\[
 \mathcal H^1(\Omega\cap J)\ge\eta S
\]
for every line segment $J$ of length $S$ in $\R^n$,
where $\mathcal H^1$ denotes the one-dimensional Hausdorff
measure. Recall also that the $n$-GCC is equivalent to
the thickness condition.

In view of \cref{cor:characterization}, to construct a
radial observable set for $P_\beta$ which fails to satisfy
the $1$-GCC, it suffices to find a thick set $E\subset\Rp$
such that the complement of $\Omega_E$ contains arbitrarily
long line segments.

Let $F$ be a measurable subset of $[0,1]$ with positive
Lebesgue measure and put
\begin{equation}\label{eq:example}
 E_F=(0,\infty)\cap\bigcup_{j=0}^\infty(2j+F).
\end{equation}
By periodicity, we have
\[
 |E_F\cap[a,a+2]|=|F|
 \qquad\text{for all }a\ge0.
\]
Hence $E_F$ is $(2,|F|/2)$-thick. On the other hand,
\[
 \bigcup_{j=0}^\infty
 \{x\in\R^n:2j+1<|x|<2j+2\}
 \subset\R^n\setminus\Omega_{E_F}.
\]
Although each of the above annuli has width one,
it contains a cylinder of fixed positive radius whose
length tends to infinity as $j\to\infty$.

Indeed, let $r_j=2j+3/2$ and let $e_1,e_2$ be two
orthogonal unit vectors in $\R^n$. Consider the line segment
\[
 J_j=\left\{r_je_1+te_2:
 |t|\le\frac{\sqrt{r_j}}2\right\},
\]
which is tangent to the sphere of radius $r_j$ at $r_je_1$.
For $|t|\le\sqrt{r_j}/2$, we have
\[
 \begin{aligned}
 0\le |r_je_1+te_2|-r_j
 &=\sqrt{r_j^2+t^2}-r_j\\
 &=\frac{t^2}{\sqrt{r_j^2+t^2}+r_j}
 \le\frac18.
 \end{aligned}
\]
It follows from the triangle inequality that
\[
 2j+1<|r_je_1+te_2+y|<2j+2
\]
whenever $|t|\le\sqrt{r_j}/2$ and $|y|\le1/8$.
Consequently, the cylinder
\begin{equation}\label{eq:unobserved-cylinder}
 \mathcal C_j=
 \left\{r_je_1+te_2+y:
 |t|\le\frac{\sqrt{r_j}}2,\quad
 y\in e_2^\perp,\quad |y|\le\frac18\right\}
\end{equation}
is contained in $\R^n\setminus\Omega_{E_F}$.
Since $\mathcal H^1(J_j)=\sqrt{r_j}\to\infty$ as
$j\to\infty$, $\Omega_{E_F}$ fails to satisfy the $1$-GCC.

We point out that this conclusion remains valid under
modifications of $\Omega_{E_F}$ on sets of Lebesgue
measure zero. In fact, given a null set $N\subset\R^n$,
it follows from Fubini's theorem that
\[
 \mathcal H^1\big((J_j+y)\cap N\big)=0
\]
for almost every $y\in e_2^\perp$ with $|y|\le1/8$.

Taking $F=(0,1)$ in \eqref{eq:example}, we obtain
an open observable set. We may also choose $F$ to be a
compact nowhere dense subset of $(0,1)$ of positive
measure. In this case, $\Omega_{E_F}$ is a closed observable
set with empty interior. Indeed, since the family
$\{2j+F\}_{j\ge0}$ is locally finite, $E_F$ is closed
in $\R$ and hence so is $\Omega_{E_F}$.
Moreover, $E_F$ contains no nontrivial interval, whereas
the image of any open ball under the mapping
$x\mapsto|x|$ contains a nontrivial interval.

Let us also compare the above examples with the geometric
conditions considered by Le Balc'h and Yu~\cite{LY}.
For $x_j=r_je_1$, we have
\[
 B(x_j,1/4)\cap\Omega_{E_F}=\emptyset.
\]
Thus, for any positive function $\rho$ satisfying
$\rho(x)\to0$ as $|x|\to\infty$,
\[
 |\Omega_{E_F}\cap B(x_j,\rho(x_j))|=0
\]
for all sufficiently large $j$. In particular,
$\Omega_{E_F}$ does not satisfy the density conditions
on shrinking balls in \cite{LY}. Similarly, for any
$a>0$, we have
\[
 (r_j-a/r_j,r_j+a/r_j)\cap E_F=\emptyset
\]
for all sufficiently large $j$. Hence the thickness of
$E_F$ at a fixed scale does not imply its thickness
at the scale $a\min\{1,r^{-1}\}$.

As a particular consequence of the above construction,
we obtain the following observability inequality, in which
both the observation time and the observability constant
can be chosen independently of $n$ and $\beta$.

\begin{corollary}\label{cor:annuli}
 Let $n\ge2$ and
 \[
 \Omega_{\mathrm{alt}}
 =\bigcup_{j=0}^\infty
 \{x\in\R^n:2j<|x|<2j+1\}.
 \]
 Then $\Omega_{\mathrm{alt}}$ satisfies the $n$-GCC
 but fails to satisfy the $1$-GCC.
 Moreover, there exist absolute constants $T_0,C>0$
 such that, for any $n\ge2$, $\beta\ge-(n-2)^2/4$,
 $T\ge T_0$ and $u_0\in L^2(\R^n)$, we have
 \[
 \norm{u_0}_2^2
 \le\frac{C}{T}\int_0^T\int_{\Omega_{\mathrm{alt}}}
 |e^{-\ii tP_\beta}u_0(x)|^2\dd x\dd t.
 \]
 The corresponding control cost in \cref{cor:control}
 is bounded by $\sqrt{C/T}$.
\end{corollary}

\begin{proof}
 Taking $F=(0,1)$ in \eqref{eq:example}, we have
 $\Omega_{\mathrm{alt}}=\Omega_{E_F}$ and $E_F$ is
 $(2,1/2)$-thick. The first assertion follows from
 \cref{prop:geometry} and the preceding construction.

 To prove the second assertion, put $K=K(1/2,1)$.
 By \eqref{intro:constants}, we have
 \[
 T_*=4\pi\sqrt{2K+1}.
 \]
 Taking $T_0=2T_*$, we obtain for $T\ge T_0$,
 \[
 C_T=\frac{4KT}{T^2-T_*^2}
 \le\frac{16K}{3T}.
 \]
 The desired estimates now follow from
 \cref{thm:full,cor:control} with $C=16K/3$.
\end{proof}

We conclude this section with a remark on the width of
the Fourier shells in Wang's question.

\begin{remark}\label{rem:wide-fails}
 In the case $\beta=0$, it follows from \cref{thm:full}
 that for any $\delta>0$, there exists a constant
 $C_{F,\delta}>0$ such that
 \[
 \norm u_{L^2(\R^n)}
 \le C_{F,\delta}\norm u_{L^2(\Omega_{E_F})}
 \]
 holds uniformly in $R>0$ for all $u\in L^2(\R^n)$
 satisfying
 \[
 \supp\widehat u\subset
 \{\xi\in\R^n:\bigl||\xi|^2-R^2\bigr|\le\delta\}.
 \]
 In view of \eqref{eq:width}, the width of the above
 Fourier shell is of order $R^{-1}$ as $R\to\infty$.
 One may ask whether the same conclusion holds if the
 spectral condition is replaced by
 \[
 \supp\widehat u\subset
 \{\xi\in\R^n:\bigl||\xi|-R\bigr|\le b\}
 \]
 for some fixed $b>0$, as in the spectral inequalities
 considered in \cite{GJM}. We show below that the answer
 is negative for every set $\Omega_{E_F}$ constructed
 in \eqref{eq:example}.

 More precisely, given $b>0$ and any sequence
 $R_j\to\infty$, there exists a sequence
 $\{u_j\}\subset L^2(\R^n)$ such that
 \[
 \norm{u_j}_2=1,\qquad
 \supp\widehat u_j\subset
 \{\xi\in\R^n:\bigl||\xi|-R_j\bigr|\le b\},
 \]
 and
 \[
 \lim_{j\to\infty}
 \norm{u_j}_{L^2(\Omega_{E_F})}=0.
 \]

 To see this, choose $A\in\mathcal S(\R)$ and
 $D\in\mathcal S(e_2^\perp)$ such that
 \[
 \norm A_2=\norm D_2=1,\qquad
 \supp\widehat A\subset[-b/4,b/4],\qquad
 \supp\widehat D\subset\{\zeta:|\zeta|^2\le b/4\}.
 \]
 We shall construct functions whose $L^2$ mass is
 concentrated in the cylinders $\mathcal C_j$ given
 by \eqref{eq:unobserved-cylinder}. For this purpose,
 define
 \[
 u_j(r_je_1+te_2+y)
 =R_j^{(n-1)/4}e^{\ii R_jt}
 A(t)D(\sqrt{R_j}\,y),
 \qquad y\in e_2^\perp.
 \]
 By a change of variables, we have
 \[
 \begin{aligned}
 \norm{u_j}_2^2
 =R_j^{(n-1)/2}
 \int_{\R}|A(t)|^2\dd t
 \int_{e_2^\perp}|D(\sqrt{R_j}\,y)|^2\dd y=\norm A_2^2\norm D_2^2=1.
 \end{aligned}
 \]
 Moreover, every $\xi\in\supp\widehat u_j$ is of
 the form
 \[
 \xi=(R_j+\sigma)e_2+\sqrt{R_j}\,\zeta,
 \qquad |\sigma|\le b/4,\quad
 \zeta\in e_2^\perp,\quad |\zeta|^2\le b/4.
 \]
 Hence, for all sufficiently large $j$,
 \[
 \begin{aligned}
 \bigl||\xi|-R_j\bigr|
 \le |\sigma|+
 \bigl||\xi|-(R_j+\sigma)\bigr|=|\sigma|+
 \frac{R_j|\zeta|^2}{|\xi|+R_j+\sigma}\le|\sigma|+|\zeta|^2\le b/2.
 \end{aligned}
 \]
 For the finitely many remaining indices, one may take
 any normalized functions with Fourier support in the
 prescribed shells.

 On the other hand, since
 $\mathcal C_j\subset\R^n\setminus\Omega_{E_F}$,
 we obtain
 \[
 \begin{aligned}
 \norm{u_j}_{L^2(\Omega_{E_F})}^2
 &\le1-\int_{\mathcal C_j}|u_j(x)|^2\dd x\\
 &=1-
 \left(\int_{|t|\le\sqrt{r_j}/2}|A(t)|^2\dd t\right)
 \left(\int_{|z|\le\sqrt{R_j}/8}|D(z)|^2\dd z\right)\\
 &\longrightarrow0
 \qquad\text{as }j\to\infty,
 \end{aligned}
 \]
 since both $r_j$ and $R_j$ tend to infinity.
 This proves the assertion.
\end{remark}
\section*{Acknowledgements}

The second author is grateful to Professor Pierre Lissy
for helpful discussions on the observability of the free
Schr\"odinger equation in higher dimensions during her stay
in France.

\noindent \textbf{Authors' addresses:}
\medskip

\noindent LONGBEN WEI, SCHOOL OF MATHEMATICAL SCIENCES, GUIZHOU NORMAL UNIVERSITY, GUIYANG 550025, P.R. CHINA. \\
EMAIL ADDRESS: \texttt{longbenwei51@gmail.com}

\medskip
\noindent HUI XU (CORRESPONDING AUTHOR), SCHOOL OF DATA SCIENCES, ZHEJIANG UNIVERSITY OF FINANCE AND ECONOMICS, HANGZHOU 310018, P.R. CHINA. \\
EMAIL ADDRESS: \texttt{huixu@zufe.edu.cn}

\end{document}